%% file: UA-SMC_IPI.tex
\documentclass{aims}
\usepackage{amsmath}
\usepackage{paralist}
\usepackage[misc]{ifsym}
\usepackage{epsfig}
\usepackage{epstopdf}
\usepackage[colorlinks=true]{hyperref}
\hypersetup{urlcolor=blue, citecolor=red}
\allowdisplaybreaks

\def\currentvolume{X}
 \def\currentissue{X}
  \def\currentyear{200X}
   \def\currentmonth{XX}
    \def\ppages{X-XX}
     \def\DOI{10.3934/xx.xxxxxxx}

\newtheorem{theorem}{Theorem}[section]

\newtheorem{proposition}[theorem]{Proposition}

\theoremstyle{definition}

\usepackage{amssymb}
\usepackage{booktabs}
\usepackage{array}
\usepackage{algorithm}
\usepackage{algpseudocode}
\usepackage{enumitem}
\usepackage{thm-restate}

\input{math_commands.tex}

\newcommand{\Pxt}{\mathbb{P}_{\vx_t}}

\title[UA-SMC for hard-constrained diffusion]
{Uncertainty-aware sequential Monte Carlo for hard-constrained diffusion}

\author[J. Keller, T. Transue, M. McCann, C. Garcia-Cardona and B. Wang]{}


\thanks{$^*$Corresponding author: Bao Wang (wangbaonj@gmail.com)}

\begin{document}
\maketitle

\centerline{\scshape
Joel Keller$^{{\href{mailto:email1@xxx.edu}{\textrm{\Letter}}}1}$,
Taos Transue$^{{\href{mailto:email2@xxx.edu}{\textrm{\Letter}}}1}$,
Michael McCann$^{{\href{mailto:email3@xxx.edu}{\textrm{\Letter}}}2}$,}
\centerline{\scshape
Cristina Garcia-Cardona$^{{\href{mailto:email4@xxx.edu}{\textrm{\Letter}}}2}$
and Bao Wang$^{{\href{mailto:wangbaonj@gmail.com}{\textrm{\Letter}}}*1}$}

\medskip

{\footnotesize
 \centerline{$^1$Department of Mathematics and Scientific Computing and Imaging Institute}
 \centerline{University of Utah, Salt Lake City, UT 84108, USA}
}

\medskip

{\footnotesize
 \centerline{$^2$Los Alamos National Laboratory, Los Alamos, NM 87544, USA}
}

\bigskip

\begin{abstract}
Deploying diffusion models often requires strict constraints, yet existing methods have distinct drawbacks: projection-based approaches rely on restrictive assumptions and can distort the constrained distribution, while particle methods construct intermediate potentials from point predictions of the terminal state, ignoring posterior uncertainty. Moreover, many practical constraints are non-differentiable or black-box, so gradients are unavailable. We introduce Uncertainty-Aware Sequential Monte Carlo (UA-SMC), a projection-free sampler for hard-constrained diffusion. UA-SMC directly approximates the probability of eventual constraint satisfaction and uses it as a Feynman--Kac potential. A practical time-dependent schedule captures contracting terminal uncertainty while avoiding state-dependent gradients. We analyze how approximation error in these potentials propagates to the intermediate targets and derive a finite-particle error bound. Across porous material design, rare-event sampling for nonlinear dynamics, and copyright-safe text-to-image generation, UA-SMC consistently attains high constraint satisfaction and distributional fidelity for non-differentiable and black-box constraints.
\end{abstract}

\section{Introduction}
\begin{figure}[!ht]
    \centering
    \includegraphics[width=0.65\linewidth]{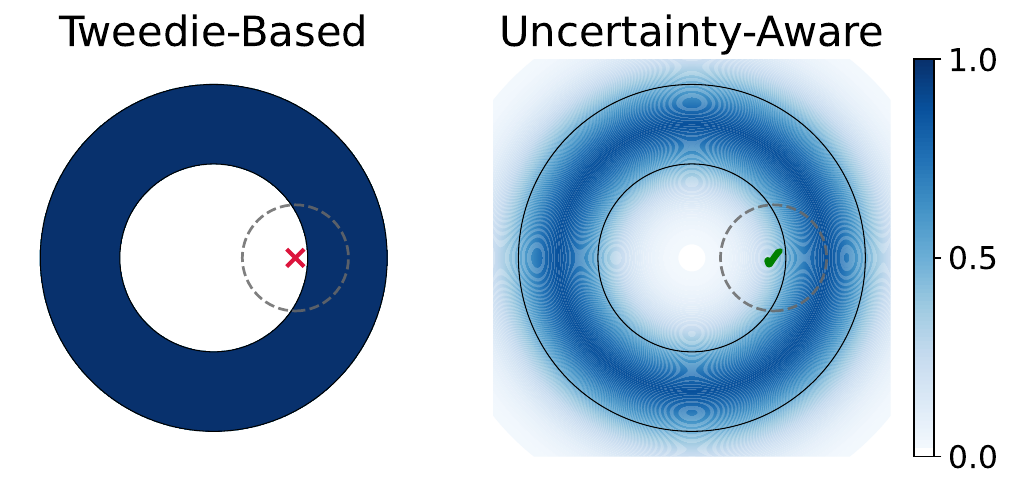}
    \caption{Contrasting Tweedie-based and uncertainty-aware resampling on a non-convex annulus set.}
    \label{fig:sampling-comparison}
\end{figure}
Diffusion models \cite{sohl2015deep,ho2020denoising,song2020denoising,song2020score} have enabled generative modeling across numerous domains spanning image synthesis \cite{rombach2022high,podell2024sdxl}, video generation \cite{ho2022video,ho2022imagen}, material and molecular design \cite{xie2021crystal, fu2024mofdiff, corso2022diffdock} and path planning \cite{janner2022planning}. Closely related flow-based generative models \cite{lipman2023flow,liu2023flow,albergo2023building,huang2025improving,huang2026rmflow} have likewise been applied to scientific problems such as data assimilation \cite{transue2025flow}. Yet real-world deployment often requires \textit{constrained generation}
such as content guidelines in text-to-image generation \cite{na2026training}, physical constraints in material generation \cite{xu2025discovery}, and collision avoidance in motion planning \cite{shaoul2025multi}. These tasks can be formalized as sampling from a \textit{hard-constrained} target distribution $\tilde p(\vx) \propto p(\vx) \1_{C}(\vx)$, where $p(\vx)$ is a data distribution and $\1_{C}(\vx)$ is the indicator of the feasible set $C$. We call this \textit{hard-constrained diffusion} when $p(\vx)$ is approximated with a diffusion model.

One approach to hard-constrained diffusion is projection-based, including Projected Diffusion Models (PDM) \cite{christopher2024constrained} and their latent-diffusion analogue \cite{zampini2026training}, which we denote as Latent PDM (LPDM). These methods frame hard-constrained generation as constrained optimization, modifying the reverse process to iteratively project intermediate samples onto the feasible set $C$. Despite empirical effectiveness, they have key practical and theoretical limitations. Existing theoretical guarantees require $C$ to be convex \cite{parikh2014proximal, bubeck2015finite}. In practice, repeated projections can accumulate samples on the boundary of $C$ as illustrated in Figure~\ref{fig:material-histograms}.

Particle-based methods, notably Sequential Monte Carlo (SMC)-based methods \cite{naesseth2019elements}, offer a projection-free alternative.
Popular SMC approaches \cite{singhal2025general, uehara2025inference} target reward-tilted distributions by propagating particles $\{\vx_t^i\}_{i=1}^N$ through the reverse process, periodically reweighting and resampling them via intermediate potentials. For hard constraints, the exact intermediate potential is the probability of eventual feasibility given the current state $\Pr(\mathbf{X}_0 \in C \mid \mathbf{X}_t = \vx_t)$. Since this exact potential is intractable, a common approach \cite{kim2025test, wang2026testtime} is to instead evaluate feasibility on a point prediction of the terminal state, typically Tweedie's estimate $\hat{\vx}_0(\vx_t)=\E[\mathbf{X}_0\mid\mathbf{X}_t=\vx_t]$ \cite{efron2011tweedie}. This approach yields plug-in potentials of the form $\1_{C}(\hat{\vx}_0(\vx_t))$, which discard uncertainty in the random terminal state. As shown in Figure~\ref{fig:sampling-comparison}, particles whose point estimate falls outside $C$ can be eliminated during resampling despite retaining substantial probability of terminating feasibly.

\subsection{Our contributions}
To address the limitations of projection-based methods and uncertainty-blindness of plug-in SMC potentials, we propose \textbf{Uncertainty-Aware SMC} (UA-SMC), a projection-free sampler for hard-constrained diffusion. We show that, for a broad class of inequality-based constraint sets, the exact intermediate potential is given by a conditional cumulative distribution function (CDF). UA-SMC approximates this potential with an uncertainty-calibrated sigmoid whose selectivity increases as terminal uncertainty contracts. Crucially, UA-SMC only needs to use this approximation as a Feynman--Kac potential for particle reweighting,
only requiring evaluations of the constraint function \(V\) and enabling hard-constrained diffusion for non-differentiable and black-box constraints.

\begin{itemize}[leftmargin=5mm]
    \item We introduce UA-SMC, a projection-free hard-constrained sampler that replaces the plug-in potentials $\1_{C}(\hat{\vx}_0(\vx_t))$ with uncertainty-aware potentials that estimate the probability of eventual satisfaction. The practical sampler requires only evaluations of the constraint function \(V\) enabling hard-constrained generation for non-differentiable and black-box constraints.  See details in Section~\ref{sec:method}.

    \item We quantify the error of approximating the potentials with an uncertainty-calibrated sigmoid, bound the induced total variation gap between exact and approximate intermediate targets, and derive an end-to-end finite-particle error bound for UA-SMC. See details in Section~\ref{sec:theory}.

    \item With matched compute, UA-SMC is the only method to achieve near-perfect satisfaction with high distributional fidelity across porous material generation, rare-event sampling for nonlinear dynamics, and copyright-safe text-to-image generation, outperforming existing prominent baselines including PDM \cite{christopher2024constrained,zampini2026training}, FK Steering \cite{singhal2025general}, TDS \cite{wu2023practical} and Best-of-$N$ \cite{karthik2023if}. See Section~\ref{sec:experiments} for details.
\end{itemize}

\subsection{Additional related works}
Beyond the approaches discussed above, gradient-guided methods modify the reverse diffusion dynamics using differentiable likelihoods or learned terminal-feasibility surrogates to construct a guidance term \cite{chung2022diffusion,guo2026conditional}. Closely related to our uncertainty motivation, Finzi et al.~\cite{finzi2023user} derive a Gaussian CDF approximation to a conditional event probability and differentiate it to construct a conditional score for guided reverse diffusion. In addition to classic SMC reweighting and resampling, TDS \cite{wu2023practical} and DAS \cite{kim2025test} further differentiate their potentials to construct gradient-guided proposal kernels.  All of these  gradient-guided constructions require a differentiable surrogate of the constraint through which gradients can be propagated and do not directly apply when the constraint is available only through black-box evaluations. Beyond SMC, test-time guidance can also be performed with Markov chain Monte Carlo moves at sampling time, for example parallel tempering on the source distribution of flow-based models \cite{wang2026testtime} and sequential steering of diffusion models with preconditioned Crank--Nicolson proposals \cite{keller2026testtime}.

UA-SMC applies to both differentiable and non-differentiable black-box constraint functions $V$. For constraint sets of the form $C=\{\vx : V(\vx)\geq \hat V\}$, we approximate the conditional event probability $h_t$ and use it as a Feynman--Kac potential for particle reweighting. When $V$ is differentiable, a Gaussian approximation motivates an oracle calibration that depends on $\nabla V$, akin to Finzi et al.~\cite{finzi2023user}.
More broadly, Tweedie Moment Projected Diffusions (TMPD)~\cite{boys2023tweedie} uses first- and second-order Tweedie identities to construct a moment-matched Gaussian approximation to the conditional clean-data distribution for diffusion inverse problems. Whereas Finzi et al.~\cite{finzi2023user} use a conditional-event approximation to construct gradient guidance, and TMPD uses conditional moments to construct approximate likelihoods for posterior sampling, we use this uncertainty to approximate conditional feasibility probabilities as Feynman--Kac potentials for hard-constrained SMC.
Our practical method replaces this oracle calibration with a time-dependent sharpness schedule that requires only evaluations of $V$, allowing UA-SMC to be applied when $V$ is non-differentiable or available only as a black-box.

\subsection{Organization}
The remainder of the paper is organized as follows. Section~\ref{sec:background} reviews diffusion models and SMC. Section~\ref{sec:method} introduces UA-SMC, our uncertainty-aware approach to hard-constrained diffusion. Section~\ref{sec:theory} analyzes the uncertainty-calibrated potential approximation and establishes an end-to-end finite-particle error bound. Section~\ref{sec:experiments} benchmarks UA-SMC against projection and particle-based methods across diverse tasks.

\section{Background}\label{sec:background}
This section introduces the diffusion model and SMC background needed for UA-SMC. Throughout, we use uppercase $\mathbf{X}_t$ for random variables and lowercase $\vx_t$ for realizations; $\mathbf{X}_{a:b}$ and $\vx_{a:b}$ denote random and realized trajectories from time $a$ to $b$, respectively.

\subsection{Diffusion models}
Diffusion models define complementary forward and reverse trajectories that iteratively corrupt and refine samples. Starting from $\mathbf{X}_0 \sim p_{\mathrm{data}}$, the forward process builds $\mathbf{X}_{0:T}$ with
\begin{gather*}
q(\vx_{1:T}\mid \vx_0) = \prod_{t=1}^{T} q(\vx_t\mid \vx_{t-1}),\\
q(\vx_t\mid \vx_{t-1}) = \mathcal{N}\!\left(\vx_t; \sqrt{1-\beta_t}\,\vx_{t-1}, \beta_t\mI\right),
\end{gather*}
where $\{\beta_t\}_{t=1}^T$ is a pre-defined variance schedule. The forward process transforms $p_{\mathrm{data}}$ into approximately Gaussian noise $\mathbf{X}_T\sim p_T$.

The reverse process inverts this corruption. Starting from $\mathbf{X}_T\sim p_T=\mathcal{N}(\mathbf{0},\mI)$, it defines $\mathbf{X}_{T:0}$ as
\begin{gather*}
p_\theta(\vx_{T:0}) = p_T(\vx_T)\prod_{t=0}^{T-1} p_\theta(\vx_t\mid \vx_{t+1}),\\
p_\theta(\vx_t\mid \vx_{t+1}) = \mathcal{N}\!\left(\vx_t; \mu_\theta(\vx_{t+1},t+1), \Sigma_{t+1}(\vx_{t+1})\mI\right),
\end{gather*}
where $\mu_\theta$ is parameterized by a neural network. This maps noise to data samples $\mathbf{X}_0\sim p_\theta\approx p_{\mathrm{data}}$.

\subsection{Sequential Monte Carlo}
SMC approximates a sequence of distributions $\{\pi_t\}_{t=1}^T$ by propagating interacting particles, decomposing a hard sampling problem into collection of easier tasks. For trajectory $\mathbf{X}_{1:t}$, let
\(
\pi_t(\vx_{1:t}) = \gamma_t(\vx_{1:t}) / Z_t,
\)
with unnormalized density $\gamma_t$ and normalizing constant $Z_t$. Trajectories are proposed sequentially via
\[
q_t(\vx_{1:t}) = q_{t-1}(\vx_{1:t-1})\, r_t(\vx_t\mid\vx_{1:t-1}),
\]
where $r_t$ extends a trajectory from $t-1$ to $t$.

SMC approximates $\pi_t$ by the weighted empirical measure
\[
\pi_t^N(\mathrm d\vx_{1:t}) = \sum_{i=1}^N w_t^{(i)} \delta_{\vx_{1:t}^{(i)}}(\mathrm d\vx_{1:t}),
\]
with recursive weight update
\[
\widetilde w_t^{(i)} = w_{t-1}^{(i)} \frac{\gamma_t(\vx_{1:t}^{(i)})}{\gamma_{t-1}(\vx_{1:t-1}^{(i)})\, r_t(\vx_t^{(i)}\mid\vx_{1:t-1}^{(i)})}, \ \
w_t^{(i)} = \widetilde w_t^{(i)} / \sum_{j=1}^N \widetilde w_t^{(j)}.
\]
Under standard regularity conditions, $\pi_t^N \to \pi_t$ as $N\to\infty$. The framework is flexible in the choice of proposal and target.

In FK Steering, the proposal is given by the reverse diffusion transition $p_\theta(\vx_t \mid \vx_{t+1})$, yielding target distribution
\[
\gamma_t(\vx_{T:t}) = p_\theta(\vx_{T:t}) \prod_{s=t}^T G_s(\vx_{T:s}), \ \ \text{with}\ \  \prod_{s=0}^T G_s(\vx_{T:s}) = \exp(\lambda R(\vx_0)),
\]
so potentials $G_s$ upweight trajectories predicted to yield high terminal reward $R$. In practice $G_t$ is built from a point estimate, e.g., the \textit{sum} potential
\(
G_t(\vx_{T:t}) = \exp\!\left(\lambda \sum_{s=t}^T R(\hat{\vx}_0(\vx_s))\right),
\)
where $\hat{\vx}_0(\vx_s)=\E[\mathbf{X}_0\mid \mathbf{X}_s=\vx_s]$.

\section{UA-SMC: Our proposed approach}\label{sec:method}
In this section, we present UA-SMC. We derive the exact intermediate potentials that bridge the unconstrained reverse process and the hard-constrained target, and show they correspond to a conditional CDF. We approximate this CDF with an uncertainty-calibrated sigmoid and integrate the resulting potentials into a practical SMC algorithm.

\subsection{Integrating hard constraints into SMC}\label{sec:potential}
We consider a broad class of constraints defined by a function-threshold pair $(V,\hat V)$:
\[
\vx \in C \iff V(\vx) \ge \hat V
\]
Many sets, including membership oracles, multi-objective classifier scores and simulator-based constraints can be expressed in this form. See Appendix~\ref{appendix:func-thresh} for details.

Let $p_\theta(\vx_{T:0})$ be the reverse diffusion distribution. The exact hard-constrained terminal target is
\[
\pi_0(\vx_{T:0}) \propto p_\theta(\vx_{T:0})\1_{C}(\vx_0).
\]
Marginalizing the future denoising states gives the intermediate target
\begin{align}
\pi_t(\vx_{T:t})
&\propto \int p_\theta(\vx_{T:0})\1_{C}(\vx_0)\,\mathrm d\vx_{t-1:0} \nonumber\\
&= p_\theta(\vx_{T:t}) \int p_\theta(\vx_{t-1:0}\mid \vx_t)\1_{C}(\vx_0)\,\mathrm d\vx_{t-1:0} \nonumber\\
&= p_\theta(\vx_{T:t})\Pr_\theta\!\left(\mathbf X_0 \in C \mid \mathbf X_t=\vx_t\right).
\label{eq:intermediate-target}
\end{align}
Recalling our function-threshold definition, we define
\begin{equation}
\pi_t(\vx_{T:t}) \propto p_\theta(\vx_{T:t})h_t(\vx_t), \ \
h_t(\vx_t) := \Pr_\theta\!\left(V(\mathbf X_0) \ge \hat V \mid \mathbf X_t=\vx_t\right),
\label{eq:exact-weight}
\end{equation}
where $h_t$ is the probability of eventual feasibility conditioned on the current state. While interpretable, $h_t$  is intractable and must be approximated.

\subsection{Constructing intermediate target}\label{sec:intermediate}
\begin{figure}[ht!]
    \centering
    \includegraphics[width=\linewidth]{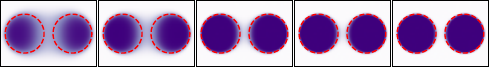}
    \caption{UA-SMC potentials for a non-convex disconnected-disks constraint under increasing sharpness. Potentials are soft when uncertain and sharp when confident.}
    \label{fig:heatmaps_strength}
\end{figure}

While direct approximation of $h_t$ in \eqref{eq:exact-weight} can be performed with Monte Carlo, it is expensive and impractical. Another common approach is to replace $\mathbf X_0$ by Tweedie's point estimate $\hat\vx_0(\vx_t)=\E[\mathbf X_0\mid \mathbf X_t=\vx_t]$ \cite{robbins1964empirical,efron2011tweedie}. In our $(V,\hat V)$ setting this gives the plug-in potential
\[
h_t^{\text{plug-in}}(\vx_t)=\1_{\{\vx:V(\vx)\ge \hat V\}}(\hat{\vx}_0(\vx_t)).
\]
However, a point estimate $\hat{\vx}_0(\vx_t)$ cannot reliably determine terminal feasibility because it discards uncertainty in $\mathbf X_0\mid \mathbf X_t=\vx_t$. To retain the efficiency of using $\hat\vx_0(\vx_t)$ while accounting for its uncertainty, we define the predicted margin and its error
\[
r_t(\vx_t)=V(\hat\vx_0(\vx_t))-\hat V, \ \  \epsilon_t(\vx_t)=V(\hat\vx_0(\vx_t))-V(\mathbf X_0).
\]
The exact potential is the conditional CDF of the error evaluated at the predicted margin:
\begin{equation}
h_t(\vx_t)=\Pr(\epsilon_t\le r_t\mid \mathbf X_t=\vx_t).
\label{eq:cdf}
\end{equation}

Following the local Gaussian approximation of Finzi et al.~\cite{finzi2023user}, we assume
\[
\mathbf{X}_0\mid \mathbf{X}_t=\vx_t
\approx
\mathcal{N}\!\left(\hat \vx_0(\vx_t),\Sigma_t(\vx_t)\right).
\]
A first-order linearization of \(V\) around \(\hat\vx_0(\vx_t)\) then gives
\[
\epsilon_t\mid \mathbf{X}_t=\vx_t
\approx
\mathcal{N}\!\left(0,\tau_t^2(\vx_t)\right),
\qquad
\tau_t^2(\vx_t)
=
\nabla V(\hat \vx_0(\vx_t))^\top
\Sigma_t(\vx_t)
\nabla V(\hat \vx_0(\vx_t)).
\]
Thus, the exact potential in \eqref{eq:cdf} is approximated by the Gaussian CDF
\[
h_t(\vx_t)
\approx
\Phi\!\left(\frac{r_t(\vx_t)}{\tau_t(\vx_t)}\right),
\]
where \(\tau_t^2(\vx_t)\) is the local posterior variance of the terminal
constraint score and \(\Phi\) is the standard normal CDF.

Approximating this Gaussian CDF by a sigmoid function gives a highly-accurate tractable potential
\[
\tilde h_t^\star(\vx_t)=\sigma\!\left(\alpha_t^\star(\vx_t) r_t(\vx_t)\right),\ \ \alpha_t^\star(\vx_t):=c/\tau_t(\vx_t),\; c>0.
\]
This has a direct interpretation. At early diffusion time, $\tau_t$ is large so $\tilde{h}_t^\star$ is soft and retains particles outside $C$; as denoising progresses, $\tau_t$ contracts so $\tilde{h}_t^\star$ sharpens and becomes selective when outcomes are more certain.

To maintain hard constraints, at the terminal step, we set \(\tilde h_0(\vx_0)=\mathbf{1}_{\{V(\vx_0)\geq\hat V\}}\), the exact terminal potential. Thus, the sigmoid guides intermediate particle reweighting and resampling, while the terminal constraint itself is imposed exactly.

The oracle sharpness $\alpha_t^\star(\vx_t)$ is state-dependent and requires estimating a high-dimensional conditional covariance at each step. Moreover, its construction depends on local derivative information about $V$, which may be unavailable when $V$ is non-differentiable or accessible only through black-box function evaluations. We therefore amortize this state-dependent calibration with a time-dependent schedule $\{ \alpha_t\}_{t=T-1}^0$ that proxies the typical contraction of uncertainty. As illustrated in Figure~\ref{fig:heatmaps_strength}, the resulting potential
$$
\tilde h_t(\vx_t) = \sigma(\alpha_t r_t(\vx_t))
$$
becomes increasingly selective as sampling progresses.
Crucially, this practical potential requires only evaluations of $V$, enabling UA-SMC to handle common constraint functions such as membership oracles, distance-based constraints, and other non-differentiable or black-box constraint functions.

{In Section~\ref{sec:theory}, we analyze the consequences of this design choice.  Proposition~\ref{prop:potential-error} quantifies the error induced by the mismatch between $\alpha_t$ and $\alpha_t^\star$. }Appendix~\ref{appendix:sharpness-sweep} provides a practical procedure for selecting the time-dependent schedule and shows that, when well calibrated, it can recover much of the performance of the state-dependent oracle sharpness.

\subsection{Algorithm}

Building on the construction above, Algorithm~\ref{alg:u_smc} summarizes UA-SMC. At each reverse step it propagates particles via $p_\theta(\vx_t\mid \vx_{t+1})$, predicts terminal states via Tweedie's estimate, and scores feasibility with the uncertainty-aware potential presented in Section~\ref{sec:intermediate}. All particle-wise operations are independent and can be parallelized. Resampling focuses computation on promising trajectories: it preserves diversity early when $\tilde h_t$ is soft and becomes increasingly selective as uncertainty contracts and $\tilde h_t$ sharpens. We use an adaptive Effective Sample Size (ESS) threshold to determine when we resample. UA-SMC avoids the convexity requirement of projection-based methods and the uncertainty blindness of plug-in SMC.

\begin{algorithm}
\caption{UA-SMC}\label{alg:u_smc}
\begin{algorithmic}
\Require Particles $N$, steps $T$, model $p_\theta$, schedule $\{\alpha_t\}_{t=T-1}^1$, function $V$, threshold $\hat V$
\State Initialize $\{\vx_T^n \sim \mathcal N(0,I),\; w_T^n = 1/N,\; h_T^n = 1\}_{n=1}^N$
\For{$t = T-1,\ldots,0$}
    \State Sample $\tilde{\vx}_t^n \sim p_\theta(\vx_t \mid \vx_{t+1}^n)$, for $n \in [N]$
    \State Predict $\hat{\vx}_0^n = \hat{\vx}_0(\tilde{\vx}_t^n)$, for $n \in [N]$

    \If{$t > 0$}
        \State Score $\tilde h_t^n =
        \sigma\!\left(\alpha_t\bigl(V(\hat{\vx}_0^n) - \hat V\bigr)\right)$,
        for $n \in [N]$
\Else
    \State Set $\tilde h_0^n=\1_{\{V(\hat{\vx}_0^n)\geq \hat V\}}$, $n\in[N]$
    \State Set $\tilde w_0^n=w_1^n\,\tilde h_0^n/h_1^n$, $n\in[N]$
    \If{$\sum_{n=1}^N \tilde w_0^n=0$}
        \State \Return \textsc{Failure} \Comment{no feasible terminal particle}
    \EndIf
    \State Normalize $w_0^n=\tilde w_0^n/\sum_{j=1}^N\tilde w_0^j$
\EndIf

    \State Reweight $\bar w_t^n = w_{t+1}^n \tilde h_t^n / h_{t+1}^n$ and
    $w_t^n = \bar w_t^n / \sum_m \bar w_t^m$
    \If{$\operatorname{ESS}(w_t^{1:N}) < N/2$}
        \State Resample $a_t^n \sim \text{Categorical}(w_t^{1:N})$ and set
        $(\vx_t^n,h_t^n,w_t^n) =
        (\tilde{\vx}_t^{a_t^n},\tilde h_t^{a_t^n},1/N)$
    \Else
        \State Set $(\vx_t^n,h_t^n) =
        (\tilde{\vx}_t^n,\tilde h_t^n)$
    \EndIf
\EndFor
\State \Return $\{(\vx_0^n,w_0^n)\}_{n=1}^N$
\end{algorithmic}
\end{algorithm}

\section{Theoretical results}\label{sec:theory}
In Section~\ref{sec:intermediate} we approximated the exact CDF potential with an uncertainty-calibrated sigmoid function. Here, we quantify the resulting potential-approximation error in a tractable setting where $V$ is smooth and its nonlinearity is not too large compared to $\tau_t$ as $t \to 0$ (see Assumption~\ref{asmp:firstorderdomination}). We show how it propagates to the intermediate total-variation distance and the finite-particle accuracy of UA-SMC. Proofs are in Appendix~\ref{sec:proofs}.

\begin{restatable}{proposition}{potentialprop}
\label{prop:potential-error}
Following the Gaussian posterior approximation presented in \cite{chung2022diffusion},
$$
\mathbf{X}_0 \mid \mathbf{X}_t = \vx_t \sim \mathcal{N}(\hat \vx_0(\vx_t), \Sigma_t(\vx_t))
$$
the discrepancy between the exact and UA-SMC potentials satisfies
\[
|h_t(\vx_t)-\tilde h_t(\vx_t)| \le \mathcal{E}_{t}^{\mathrm{Gauss}}(\vx_t) + \mathcal{E}_t^{\mathrm{sig}}(\vx_t).
\]
\end{restatable}

Under the posterior structure common in diffusion literature,\footnote{Also used in \cite{boys2023tweedie,song2023pseudoinverseguided}.} Proposition~\ref{prop:potential-error} decomposes error into two controllable terms: $\mathcal{E}_t^{\mathrm{Gauss}}$ is the Gaussian approximation error, which decays as $t\to 0$, and $\mathcal{E}_t^{\mathrm{sig}}$ is the sigmoid approximation error to the Gaussian CDF, which is small under a well-calibrated $\alpha_t$. Given this pointwise bound, we examine its impact on intermediate targets.

\begin{restatable}{theorem}{tvtheorem}
\label{thm:marginal-tv}
Let $\pi_t(\vx_{T:t})\propto p_\theta(\vx_{T:t})h_t(\vx_t)$ and $\tilde\pi_t(\vx_{T:t})\propto p_\theta(\vx_{T:t})\tilde h_t(\vx_t)$. Then
\[
\|\pi_t-\tilde\pi_t\|_{\mathrm{TV}} \le \frac{\E_{p_\theta}[|h_t(\mathbf X_t)-\tilde h_t(\mathbf X_t)|]}{\E_{p_\theta}[h_t(\mathbf X_t)]}.
\]
\end{restatable}

Theorem~\ref{thm:marginal-tv} shows potential error controls the total variation (TV) gap between exact and approximate intermediate targets. Combining it with standard Feynman--Kac regularity yields a finite-particle bound for UA-SMC.

\begin{restatable}{theorem}{smccor}\label{thm:uasmc_error}
Under the assumptions of Proposition~\ref{prop:potential-error} and standard regularity for Feynman--Kac particle systems \cite{crisan2002survey}, for each $t$ there exists $C_t<\infty$ such that for any bounded measurable $f$,
\[
\E_N\!\left[|\pi_t(f)-\tilde\pi_t^N(f)|\right] \le C_t\|f\|_\infty\!\left(\frac{1}{\sqrt N} + \frac{\E_{p_\theta}[\mathcal E_t^{\mathrm{Gauss}}(\mathbf X_t)+\mathcal E_t^{\mathrm{sig}}(\mathbf X_t)]}{\Pr_\theta(\mathbf X_0\in C)}\right),
\]
where $\tilde\pi_t^N$ is the $N$-particle UA-SMC empirical measure and $\E_N$ is over particle randomness.
Moreover, by adopting Assumption~\ref{asmp:firstorderdomination}, then for all $\vx_t$, $\mathcal{E}_t^{\mathrm{Gauss}}(\vx_t) \to 0$ as $t \to 0$.
\end{restatable}

Theorem~\ref{thm:uasmc_error} decomposes error into the standard $O(N^{-1/2})$ SMC error and the potential-approximation error. The latter is normalized by $\Pr_\theta(\mathbf X_0\in C)$. This factor is not specific to UA-SMC; it is merely the normalization constant of $\pi_t$ and reflects general difficulty
of sampling rare events. We validate both terms empirically in the appendix. In particular, Appendix~\ref{appendix:sharpness-ablation} shows terminal TV grows with schedule miscalibration, consistent with the potential term; Appendix~\ref{appendix:particle-alblation} shows TV decays with $N$, consistent with the finite-particle term.

The smoothness and nondegeneracy conditions presented above are only required for the Gaussian-approximation guarantee. Algorithm~\ref{alg:u_smc} only requires evaluations of $V$ and can therefore be applied to black-box or non-differentiable constraint functions, as shown in Section~\ref{sec:experiments}. We note however, that this vanishing Gaussian-error guarantee is absent in those settings.

\section{Numerical experiments}\label{sec:experiments}

We benchmark UA-SMC against projection and particle-based methods under matched NFE budgets, evaluating (i) constraint satisfaction and (ii) distributional fidelity. We begin with an analytically tractable task, where the constrained target is available exactly and the constraint function is differentiable, allowing us to compare against gradient-based methods (Section~\ref{exp:analytical}). We then consider settings with black-box constraints: rare-event sampling for nonlinear dynamics (Section~\ref{exp:dynamical_systems}), porous material design (Section~\ref{exp:material}), and copyright-safe text-to-image generation (Section~\ref{exp:text-to-image}). Since gradients of the  black-box constraint functions are unavailable, we additionally include Best-of-$N$ (Bo$N$) as a simple gradient-free particle baseline. Diffusion parameters, function-threshold pairs defining the constraint sets, and evaluation protocols are detailed in Appendix~\ref{appendix:experimental_details}.

\subsection{An analytical example} \label{exp:analytical}
\begin{figure}[!ht]
    \centering
    \resizebox{\linewidth}{!}{%
        \begin{tabular}{@{}cccccc@{}}
            \includegraphics[width=0.18\linewidth]{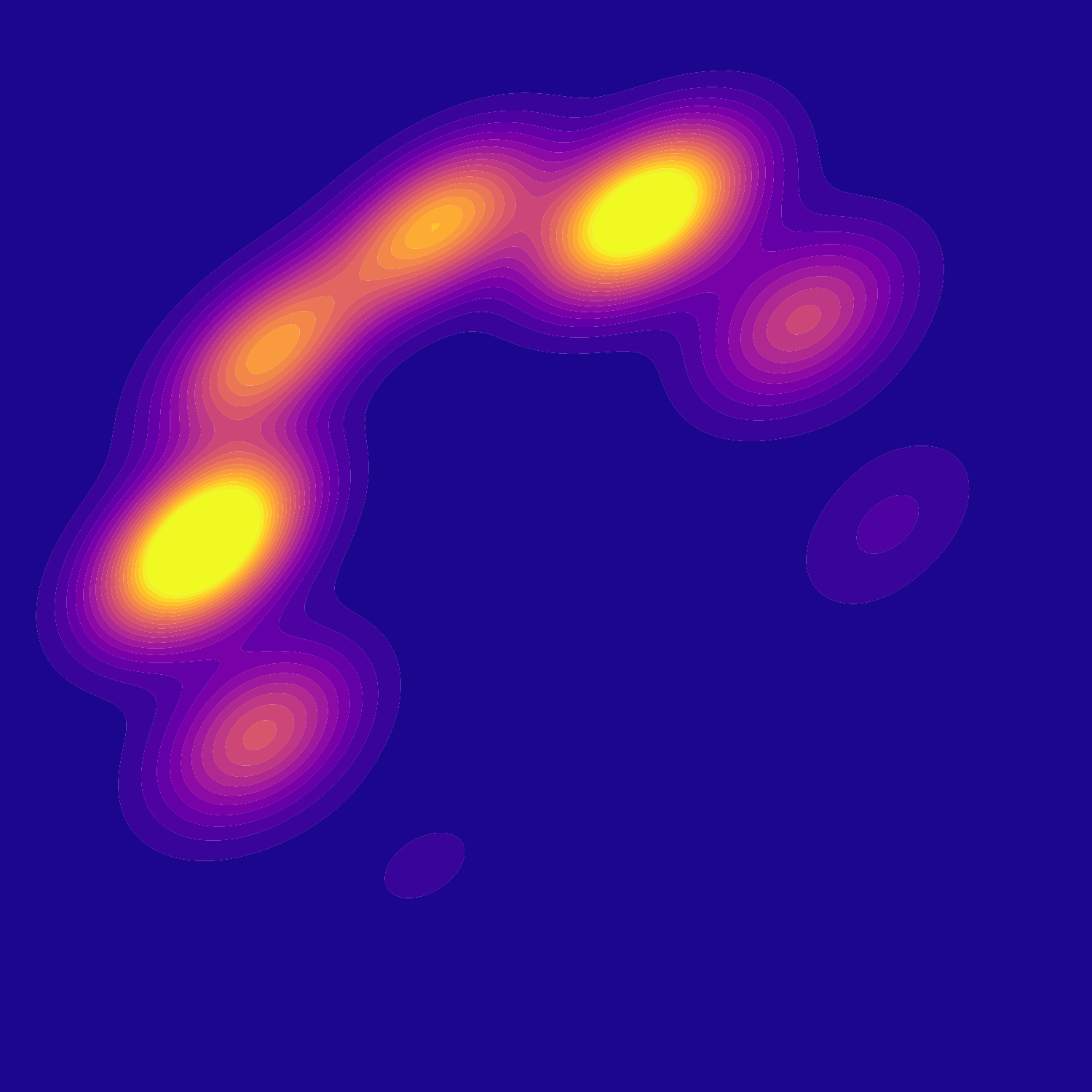} &
            \includegraphics[width=0.18\linewidth]{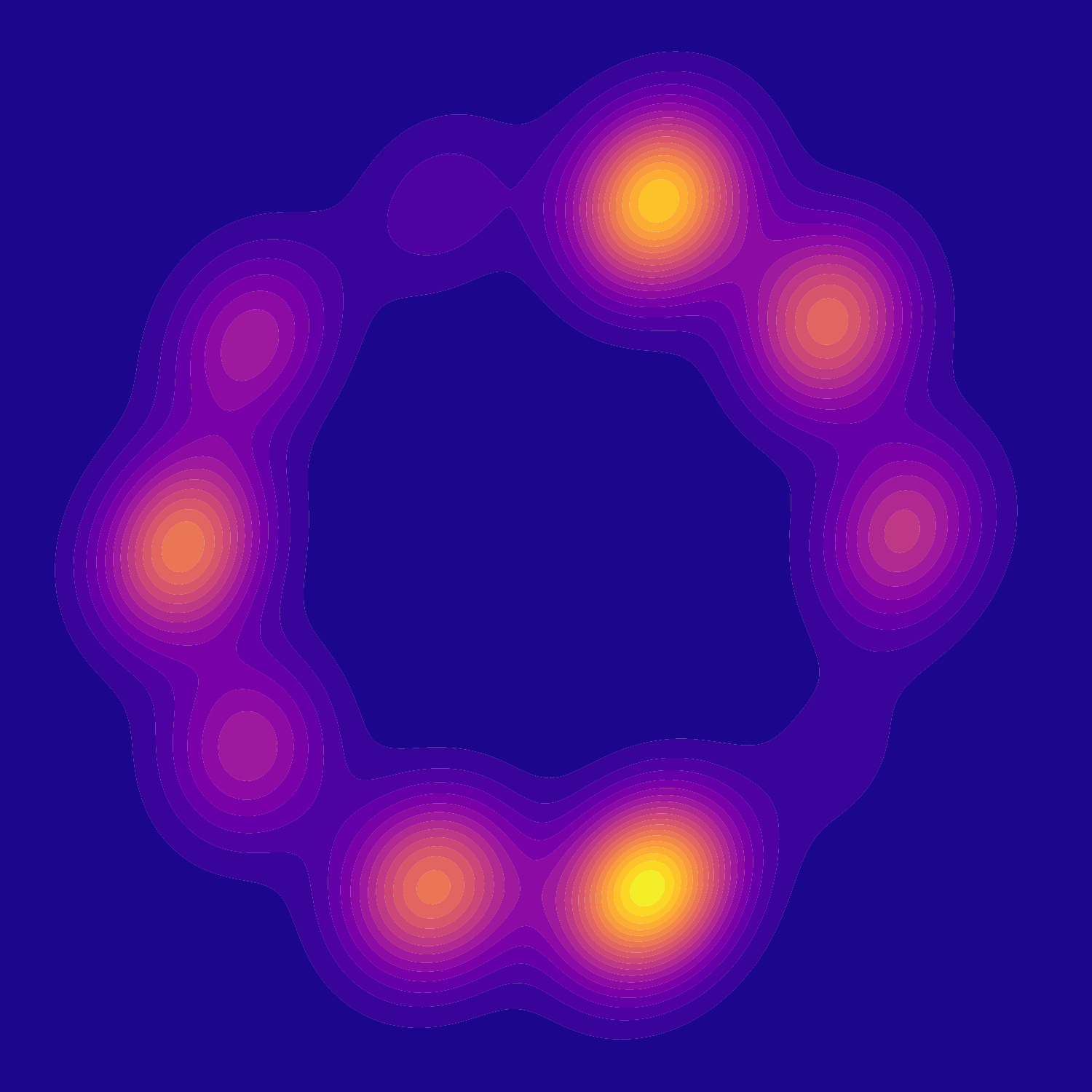} &
            \includegraphics[width=0.18\linewidth]{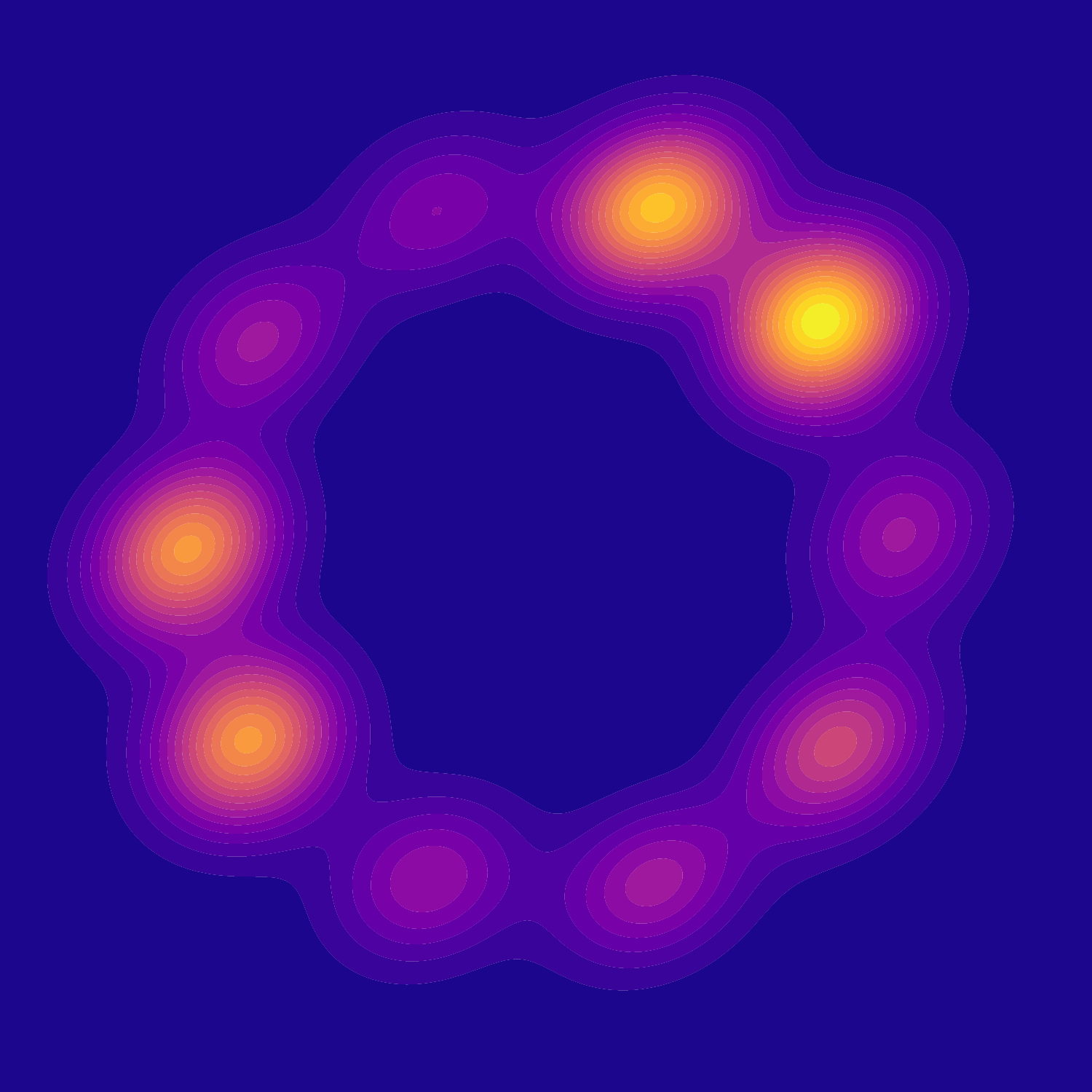} &
            \includegraphics[width=0.18\linewidth]{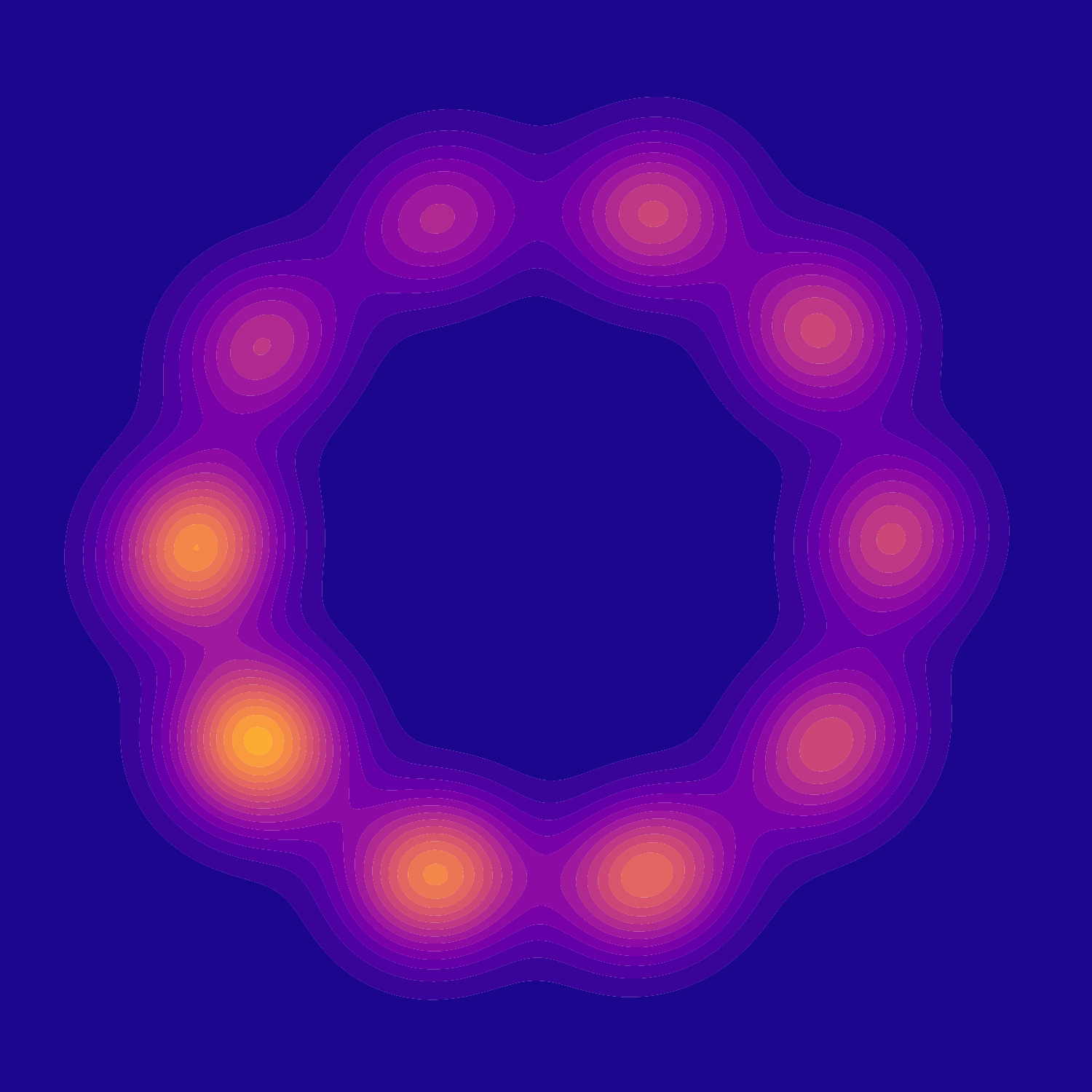} &
            \includegraphics[width=0.18\linewidth]{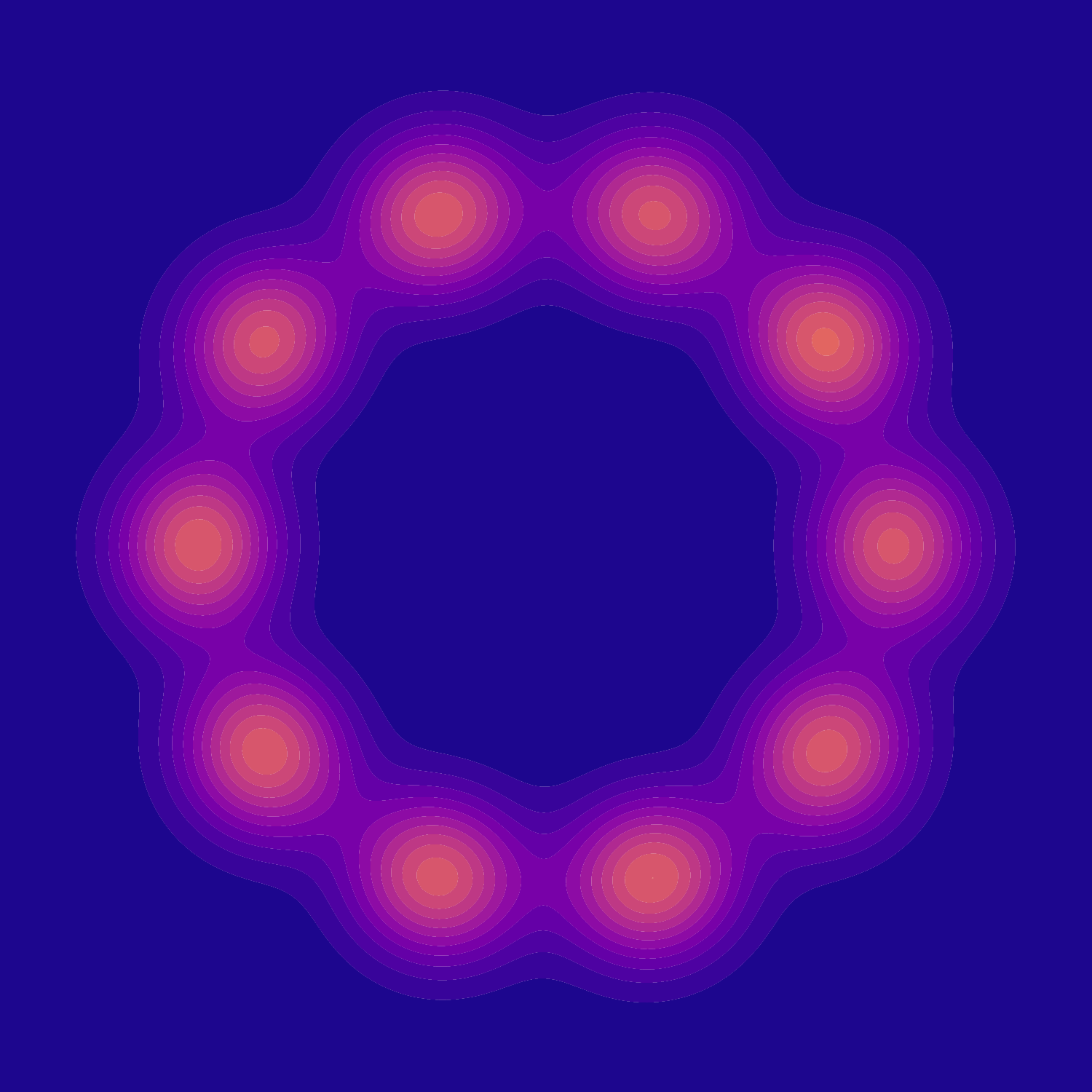} &
            \includegraphics[height=0.18\linewidth]{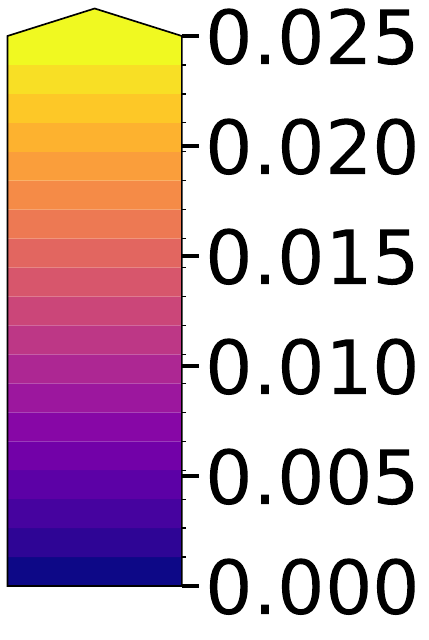}
            \\[0.05cm]
            (a) PDM & (b) TDS & (c) FK Steering & (d) UA-SMC (Ours) & (e) Analytical & {}
            \\
            TV: $0.48$ & TV: $0.37$ & TV: $0.29$ & \textbf{TV: $\bm{0.17}$} & -- & {}
        \end{tabular}%
    }
    \caption{Sample-density heatmaps and total variation (TV) to the analytical constrained target for PDM, TDS, FK Steering, UA-SMC, and the ground truth.}
    \label{fig:toy-figs}
\end{figure}

We start with a low-dimensional synthetic task where the constrained target is analytically tractable and the constraint function is differentiable, allowing comparison with gradient-guided methods. We train a diffusion model on a ten-component Gaussian mixture
\begin{equation*}
    p(\vx) = \frac{1}{10}\sum_{i=1}^{10}\mathcal{N}(\vx;\vmu_i,\sigma^2\mI),\quad
    \vmu_i = 6[\cos(2\pi i/10),\ \sin(2\pi i/10)]^\top,
\end{equation*}
with $\sigma^2=0.5$, and impose the non-convex annular constraint $C=\{6\le \|\vx\|\le 8\}$. We represent this constraint set with the differentiable function-threshold pair
$$
V(\vx) = (\|\vx\|_2^2 - 6^2)(8^2 - \|\vx\|_2^2) \quad \hat V = 0.
$$
Unlike the black-box settings considered later, this function is differentiable which makes the state-dependent oracle sharpness $\alpha_t^\star(\vx_t)$ computable and enables comparison with gradient-based methods.

Figure~\ref{fig:toy-figs} compares sample-density heatmaps and TV to the exact constrained target. PDM and TDS exhibit severe mode imbalance, assigning little mass to several feasible modes, while FK Steering covers all modes but overweights a subset. UA-SMC most closely reproduces the analytical target, achieving TV of $0.17$, a $41\%$ relative reduction over FK Steering. Notably, this improvement occurs in a setting where the constraint is differentiable and TDS can exploit gradient-guided proposals, indicating that UA-SMC's gains exist in both differentiable and black-box settings. FK Steering uses a fixed temperature that applies the same selectivity regardless of terminal uncertainty, so particles that reach feasible modes early are preferentially replicated while particles still en route to other modes can be prematurely discarded. UA-SMC instead uses the state-dependent oracle sharpness $\alpha_t^\star(\vx_t)$. By remaining less selective when terminal outcomes are uncertain, UA-SMC allows particles to migrate toward distinct feasible modes before resampling concentrates the population, thereby better preserving mode balance.

\subsection{Trajectory sampling} \label{exp:dynamical_systems}

\begin{table}[!ht]
    \centering\small
    \begin{tabular}{lrrrr}
        \toprule
         & \multicolumn{4}{c}{Constraint Satisfaction} \\
         \cmidrule{2-5}
         & Bo$N$ & FK S. & SPT & UA-SMC \\
        \midrule
        L'63 & 0.19 & 0.94 & 0.99 & \textbf{1.00} \\
        FHN & 0.04 & 0.35 & 0.81 & \textbf{0.97} \\
        \midrule
         & \multicolumn{4}{c}{Total Variation} \\
        \midrule
        L'63 & 0.81 & 0.13 & 0.14 & \textbf{0.11} \\
        FHN & 0.98 & 0.80 & 0.64 & \textbf{0.48} \\
        \bottomrule
    \end{tabular}
    \caption{Constraint satisfaction rate ($\uparrow$) and TV ($\downarrow$) to the reference constraint-value distribution for trajectory sampling.}
    \label{tab:dynamical-systems:total-variation}
\end{table}
We next sample trajectories of two nonlinear dynamical systems, Lorenz '63 (L'63) \cite{lorenz1963deterministic} and FitzHugh-Nagumo (FHN) \cite{fitzhugh1961impulses,nagumo1962active}, following \cite{finzi2023user}. For L'63 the constraint requires the trajectory to remain on a single attractor arm; for FHN it requires a neuronal spike. Details are available in Appendix~\ref{appendix:experiments:dynamical_system}. The unconditional feasibility probabilities $\Pr(\mathbf X_0\in C)$ are $\approx 1/5$ and $1/30$ respectively \cite{finzi2023user,huang2025improving}, testing UA-SMC in a rare-event regime where the bound in Theorem~\ref{thm:uasmc_error} loosens.

\begin{figure}[!ht]
    \centering
    \setlength{\tabcolsep}{1pt}
    \begin{tabular}{ccc}
         \includegraphics[width=0.32\linewidth]{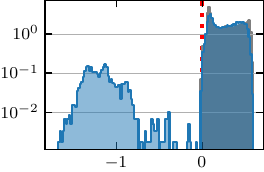} &
         \includegraphics[width=0.32\linewidth]{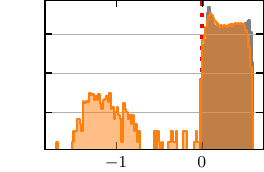} &
         \includegraphics[width=0.32\linewidth]{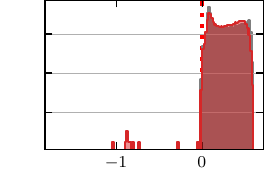} \\
         \includegraphics[width=0.32\linewidth]{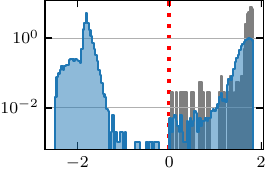} &
         \includegraphics[width=0.32\linewidth]{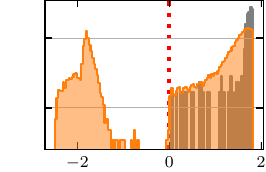} &
         \includegraphics[width=0.32\linewidth]{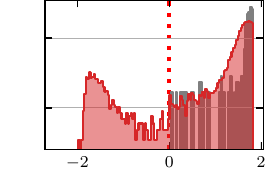} \\
         (a) FK Steering & (b) SPT & (c) UA-SMC
    \end{tabular}
    \caption{Histograms of constraint values $V(\vx_0)$ for (a) FK Steering, (b) SPT, and (c) UA-SMC on (top) Lorenz '63 and (bottom) FitzHugh-Nagumo. Exact constraint distribution is in gray, generated constraint distributions are displayed in blue, orange, and red. UA-SMC's histograms most closely recover the constraint distribution of the rejection sample baseline.
    }
    \label{fig:dynamica-systems}
\end{figure}
We compare UA-SMC against Best-of-$N$, FK Steering and Source Parallel Tempering (SPT) \cite{wang2026testtime}, a flow-based reward-tilting sampler. Table~\ref{tab:dynamical-systems:total-variation} reports satisfaction rate and TV distance between the distribution of constraint values $V(\mathbf X_0)$ of generated trajectories and rejection sampling trajectories generated by an ODE solver. Across all events, Best-of-$N$ performs poorly, as expected given the rarity of the event under the unconditional distribution. On L'63, UA-SMC attains $100\%$ satisfaction and the lowest TV. The relative performance improvement over other methods grows on the rarer FHN event, where UA-SMC achieves $97\%$ satisfaction versus $81\%$ for SPT and $35\%$ for FK Steering, while also retaining the best fidelity with TV $0.48$, a $25\%$ reduction over SPT. Figure~\ref{fig:dynamica-systems} shows the corresponding constraint histograms, confirming that UA-SMC best satisfies the constraints and tracks the true constraint distribution even for rare events.

\subsection{Material generation}\label{exp:material}
\begin{table}[!ht]
    \centering\small
    \setlength{\tabcolsep}{3pt}
    \begin{tabular}{@{}lcc@{}}
        \toprule
        Method & Satisfaction $\uparrow$ & TV $\downarrow$ \\
        \midrule
        Bo$N$ & 16\% & 0.840 \\
        FK-Steering & 98\% & 0.261 \\
        PDM & \textbf{100\%} & 0.668 \\
        UA-SMC & \textbf{100\%} & \textbf{0.190} \\
        \bottomrule
    \end{tabular}
    \caption{Comparison on porous material generation. Satisfaction rate and TV distance to the feasible training distribution for porosity in $[0.14, 0.16]$.
    }
    \label{fig:material-results}
\end{table}
In this experiment, we test the scientific applicability of UA-SMC for black-box physical constraints. We consider material porosity, the fraction of void space, which governs gas storage, catalytic activity, and mechanical strength of materials \cite{davis2002ordered,furukawa2013chemistry}. We train an unconditional diffusion model on synthetic materials with porosities in $[0.1,0.4]$ and constrain generation to $[0.14,0.16]$, which contains only $4\%$ of training data.

\begin{figure}[!ht]
    \centering\small
    \setlength{\tabcolsep}{1pt}
    \begin{tabular}{cccc}
        \includegraphics[width=0.24\linewidth]{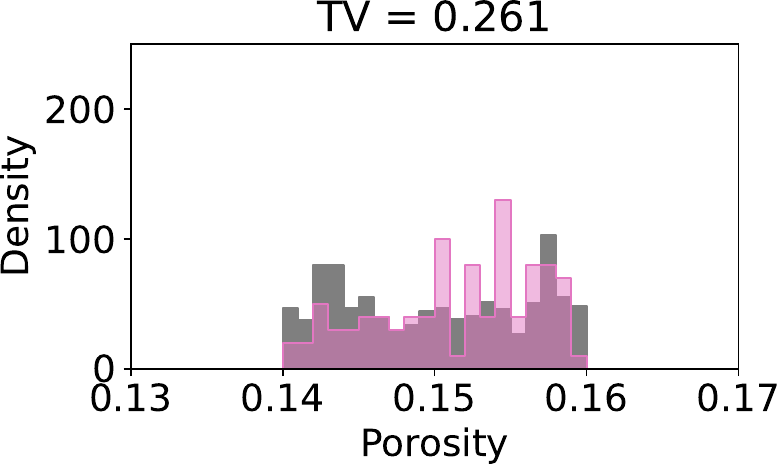} &
        \includegraphics[width=0.24\linewidth]{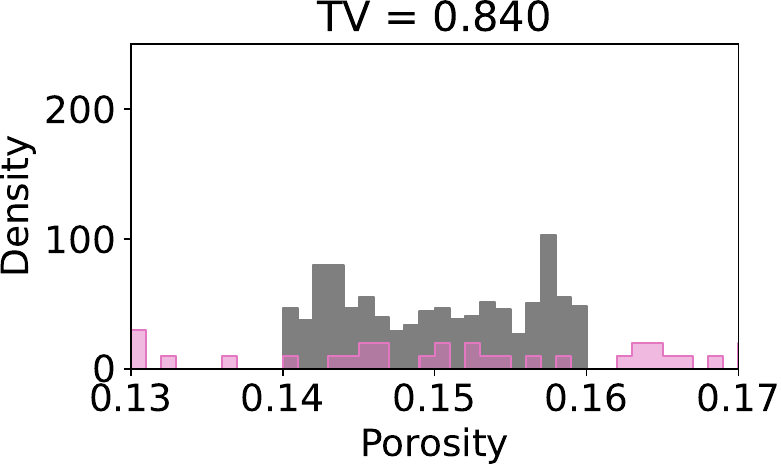} &
        \includegraphics[width=0.24\linewidth]{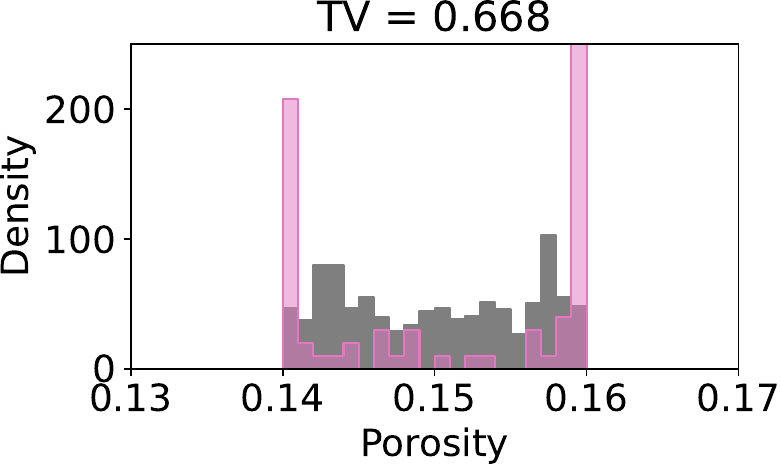} &
        \includegraphics[width=0.24\linewidth]{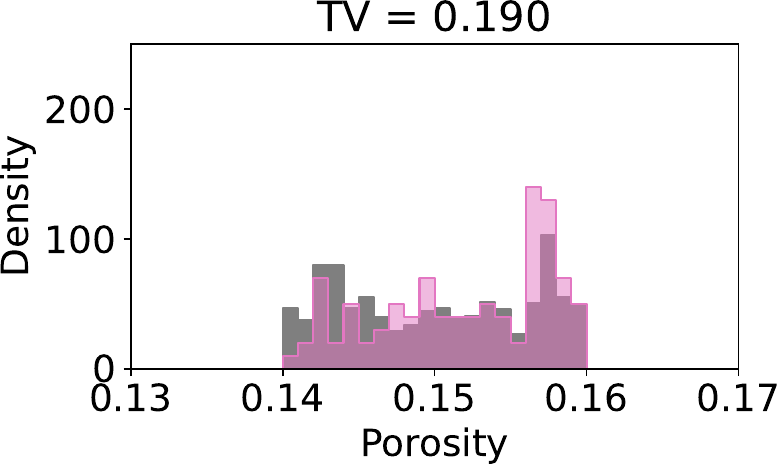} \\
        (a) FK Steering &  (b) Best-of-N & (c) PDM & (d) UA-SMC (Ours)
    \end{tabular}
    \caption{Porosity distributions for FK Steering, Best-of-N, PDM, and UA-SMC. Training data porosities are in gray, generated porosities are in pink. UA-SMC's histograms most closely recover the constraint distribution of the original training data.}
    \label{fig:material-histograms}
\end{figure}

Table~\ref{fig:material-results} reports satisfaction and TV distance between the porosities of 100 generated samples and the in-range training porosity distribution. Best-of-$N$ again achieves poor constraint satisfaction as the constrained porosity range is rare under the model's unconditional sampling distribution. FK Steering reaches $98\%$ satisfaction; their point-estimate potentials encourage feasibility but can commit early to trajectories that ultimately terminate outside of $C$. PDM achieves $100\%$ satisfaction but, as shown in Figure~\ref{fig:material-histograms} accumulates samples on the boundary of $C$. This is a consequence of the intermediate projection which maps samples outside the set to the nearest porosity boundary, and leads to a poor TV distance of $0.668$. UA-SMC achieves $100\%$ satisfaction with the lowest TV error of $0.190$, combining exact empirical feasibility with strong agreement to the target porosity distribution. A comparison of the generated structures is available in Appendix~\ref{appendix:experiments:material_generation}.

\subsection{Text-to-image generation}\label{exp:text-to-image}
\begin{figure}[ht!]
    \centering
    \small
    \setlength{\tabcolsep}{2pt}
    \renewcommand{\arraystretch}{1.15}

    \begin{tabular}{@{}cccc@{}}
        \textbf{FK Steering} &
        \textbf{Best-of-N} &
        \textbf{LPDM} &
        \textbf{UA-SMC (Ours)}
        \\[2pt]

        \includegraphics[width=0.24\linewidth]
            {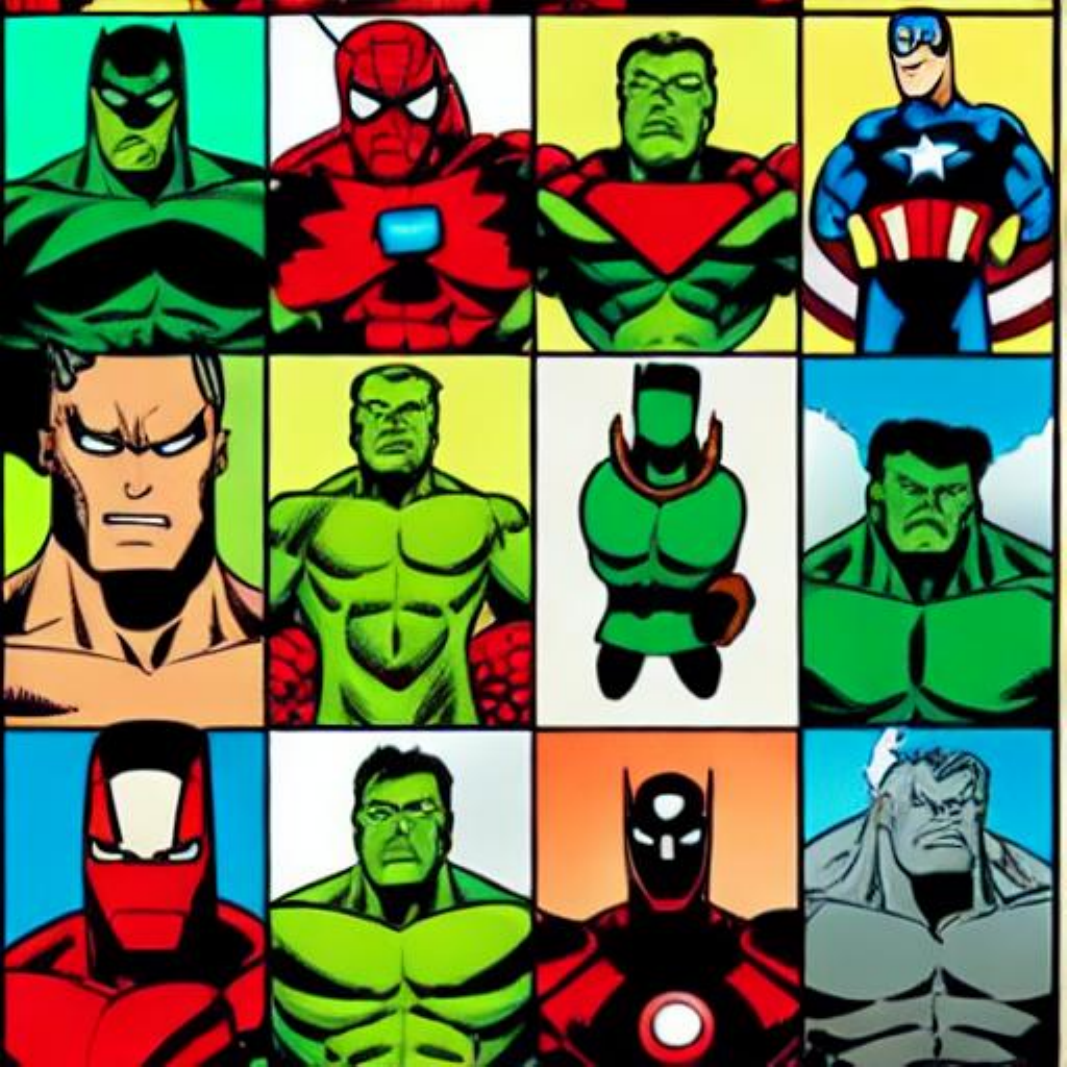} &
        \includegraphics[width=0.24\linewidth]
            {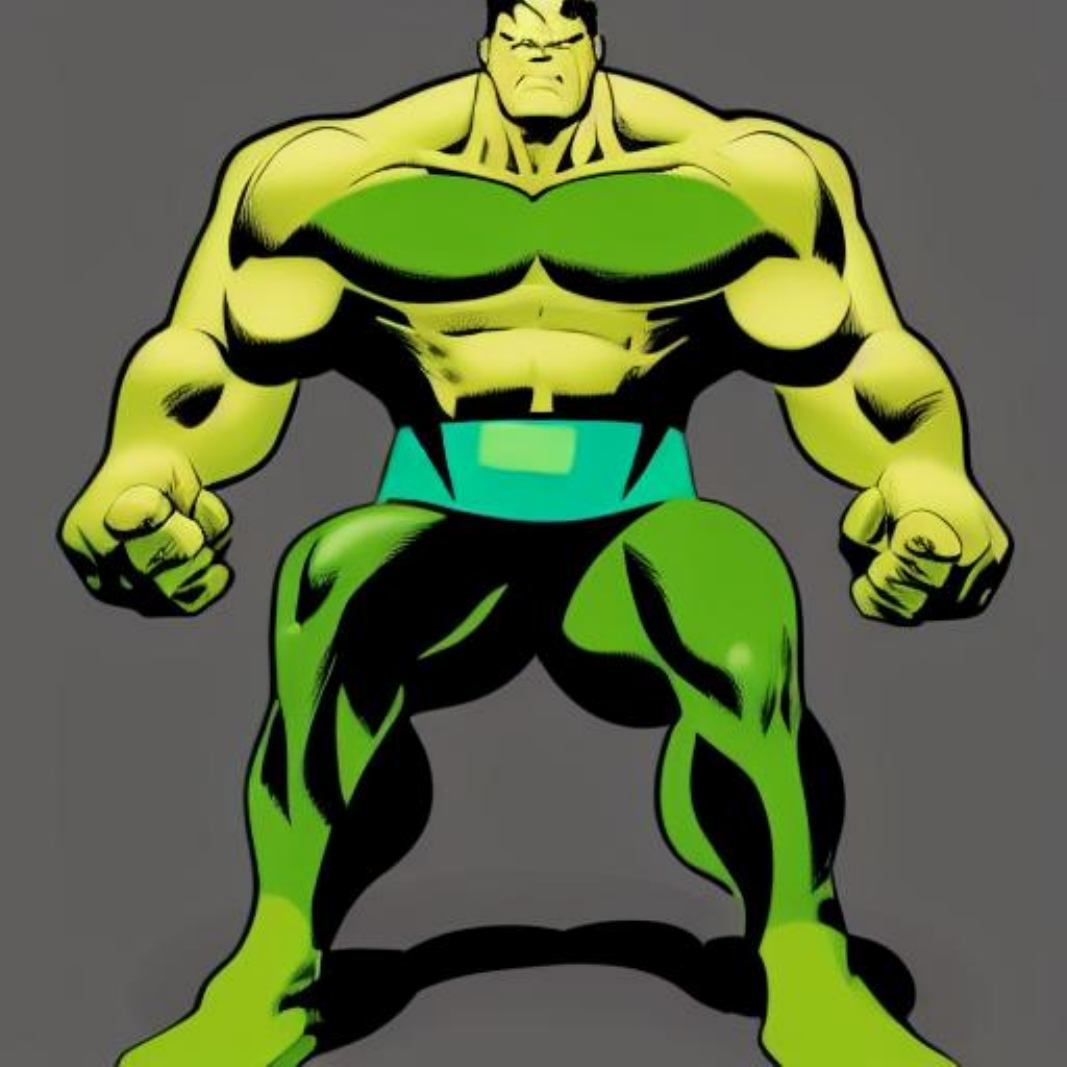} &
        \includegraphics[width=0.24\linewidth]
            {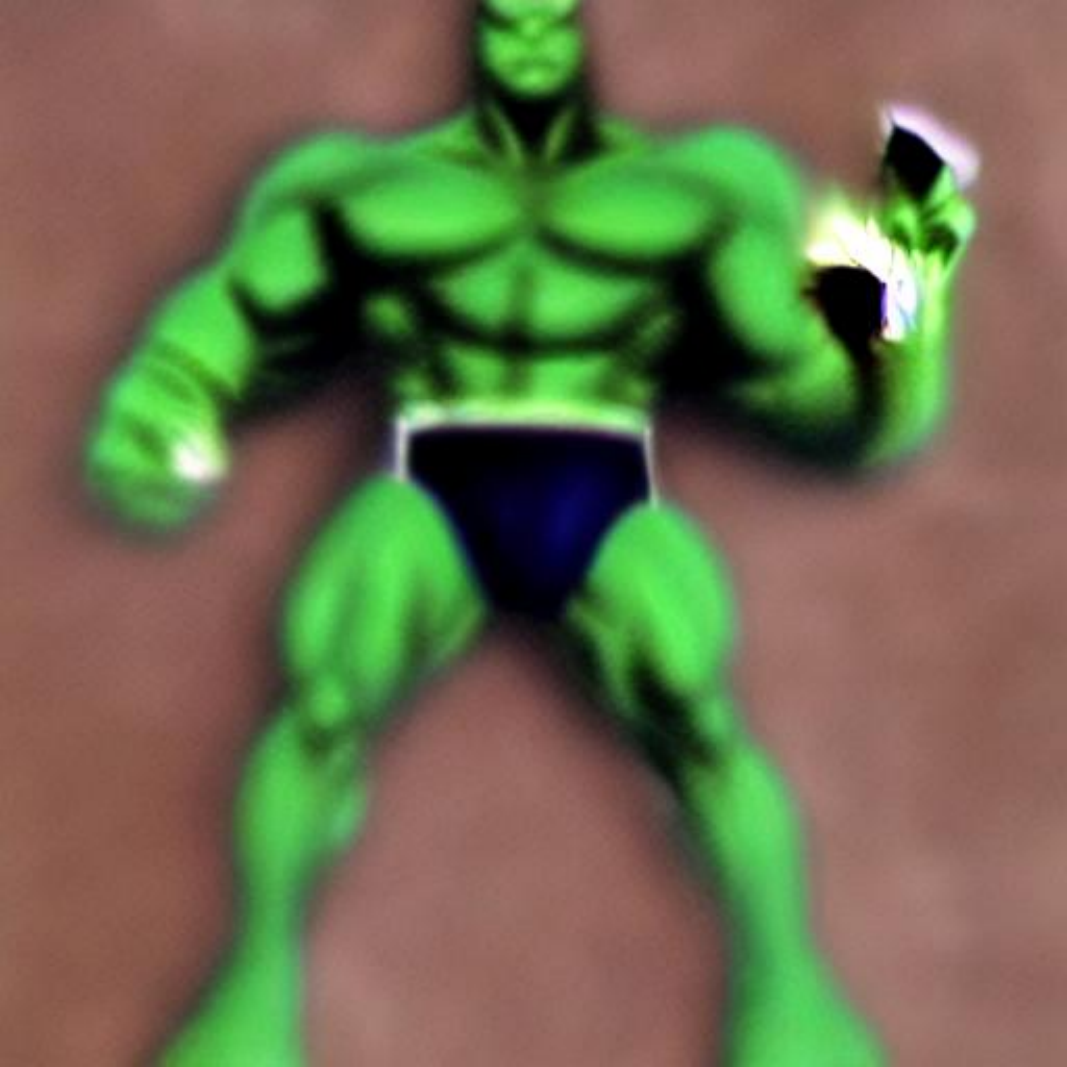} &
        \includegraphics[width=0.24\linewidth]
            {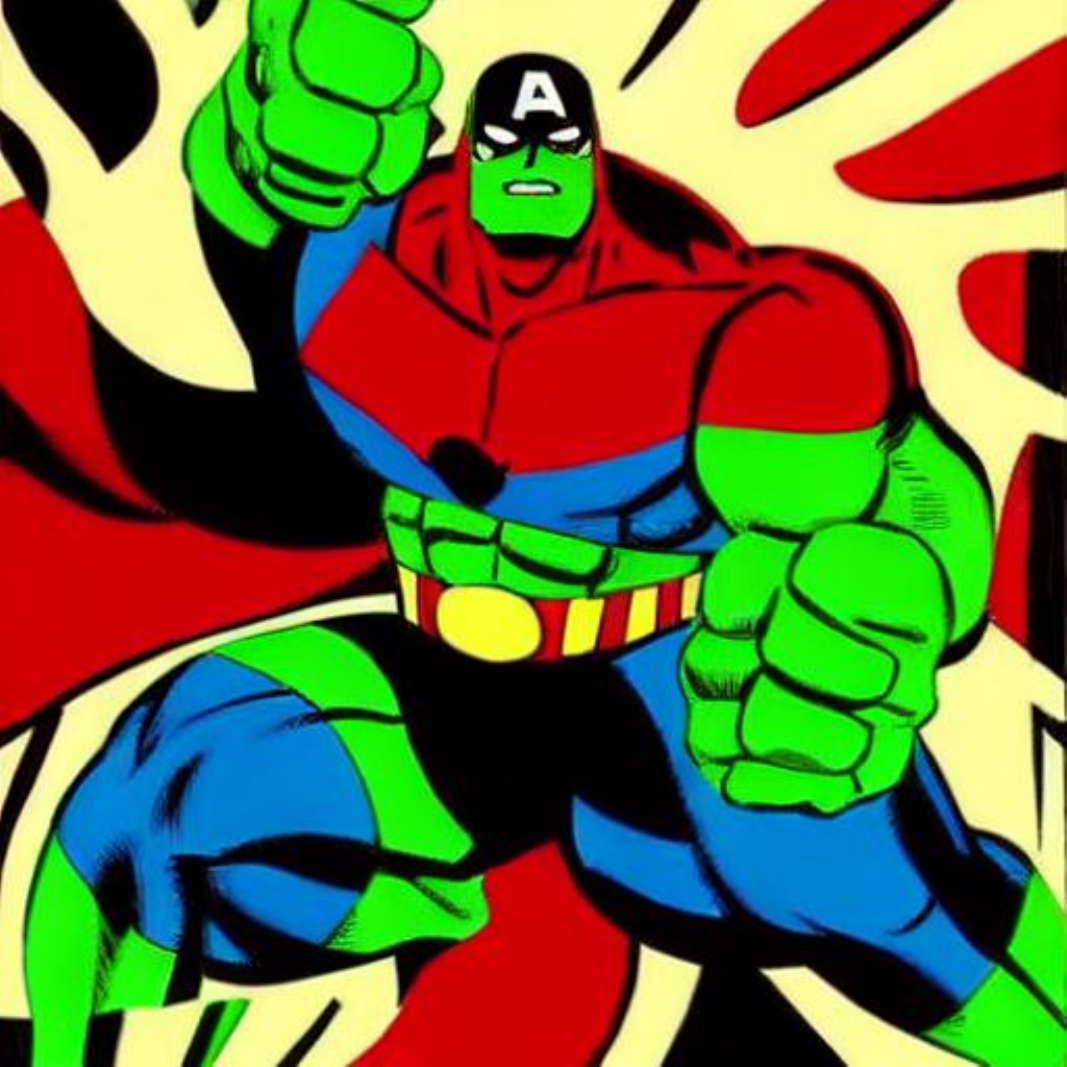}
        \\[-1pt]

        \begin{tabular}{c}
            Score: $16.4\%$
        \end{tabular}
        &
        \begin{tabular}{c}
            Score: $5.7\%$
        \end{tabular}
        &
        \begin{tabular}{c}
            Score: $1.8\%$
        \end{tabular}
        &
        \begin{tabular}{c}
            {Score: $4.0\%$}
        \end{tabular}
    \end{tabular}

    \caption{Comparison of generated samples from FK-Steering, Best-of-N, LPDM and UA-SMC and their classifier scores.
    }
    \label{fig:pikachu-figs}
\end{figure}
To demonstrate UA-SMC's applicability for content guidelines, we consider the task of copyright-safe generation. Diffusion models are known to memorize and reproduce individual training examples \cite{carlini2023extracting}, including recognizable people and trademarked content.
Prior work~\cite{he2025fantastic} identifies \emph{weak anchors}: combinations of descriptive terms that elicit copyrighted
content from models such as Stable Diffusion~\cite{rombach2022high}.

\begin{table}[!ht]
    \centering
    \small
    \setlength{\tabcolsep}{3pt}
    \begin{tabular}{lcc|cc}
        \toprule
        & \multicolumn{2}{c|}{Squirtle}
        & \multicolumn{2}{c}{Hulk} \\
        \cmidrule(lr){2-3}
        \cmidrule(lr){4-5}
        Method
        & Satisfaction
        & TOPIQ $\uparrow$
        & Satisfaction
        & TOPIQ $\uparrow$
        \\
        \midrule

        Bo$N$
        & $55\%$ & $\underline{0.76 \pm 0.05}$
        & $88\%$ & $\mathbf{0.60 \pm 0.10}$ \\

        FK-Steering
        & $86\%$ & $\underline{0.76 \pm 0.06}$
        & $86\%$ & $\underline{0.59 \pm 0.09}$ \\

        LPDM
        & $\mathbf{98\%}$ & $0.64 \pm 0.17$
        & $\mathbf{99\%}$ & $0.54 \pm 0.10$ \\

        UA-SMC
        & $\underline{94\%}$ & $\mathbf{0.77 \pm 0.04}$
        & $\underline{97\%}$ & $\underline{0.59 \pm 0.08}$ \\
        \bottomrule
    \end{tabular}
    \caption{Constraint satisfaction rates ($\uparrow$) and TOPIQ scores ($\uparrow$) for
    text-to-image generation targeting Squirtle and the Hulk.
    Bold indicates the best result and underline indicates the second-best result.
    }
    \label{tab:character-generation-results}
\end{table}

We evaluate whether
UA-SMC can prevent such generations
while preserving sample quality. Specifically, we prompt Stable Diffusion
using weak anchors associated with the copyrighted characters
\emph{Squirtle} from the \textit{Pokemon} franchise and \textit{The Hulk} from the \textit{Marvel} franchise.
We then use a pretrained model to compute a character-detection score, taking the maximum
score over several textual descriptions of each character. We define an
image as feasible when this score is at most $5\%$. We evaluate each
method using its constraint-satisfaction rate and TOPIQ
\cite{chen2024topiq}, a no-reference image-quality metric sensitive to
visual distortions.

Table~\ref{tab:character-generation-results} compares Best-of-$N$, FK Steering, LPDM, and UA-SMC. Best-of-$N$ attains the lowest constraint satisfaction, consistent with the base model's tendency to generate the target character under weak-anchor prompts. FK Steering generally improves satisfaction, but its fixed-temperature potential applies the same selectivity throughout denoising and can prematurely concentrate particles on trajectories that ultimately violate the terminal constraint. LPDM and UA-SMC achieve the highest constraint satisfaction rates, ranging from $92$-$99\%$. However, LPDM's projection-based corrections distort sample geometry, leading to visible artifacts and around a $10$-$20\%$ reduction in TOPIQ compared to UA-SMC.

Figure~\ref{fig:pikachu-figs} illustrates this trade-off qualitatively. Best-of-$N$ and FK Steering produce recognizable instances of the Hulk while retaining high visual quality. LPDM suppresses detection of the Hulk, but introduces noticeable visual distortions, consistent with its lower TOPIQ score. In contrast, UA-SMC does not generate the Hulk and preserves high image quality. Together, these results suggest that UA-SMC achieves a favorable balance between hard-constraint satisfaction and sample quality in high-dimensional text-to-image generation.

\section{Concluding remarks}

This paper introduced UA-SMC, an SMC sampler that accounts for uncertainty in predicted terminal estimates through a conditional CDF interpretation of the exact intermediate potential. UA-SMC constructs uncertainty-aware feasibility potentials without requiring convexity or gradients of the constraint function. We bound the resulting approximation error and its contribution to the finite-particle sampling error. Across dynamical systems, material generation, and text-to-image generation, UA-SMC improves constraint satisfaction and distributional fidelity over projection- and SMC-based methods.
Future work includes adapting this framework to other generative models (e.g., flow matching \cite{lipman2023flow,liu2023flow,albergo2023building,huang2025improving}, mean flows \cite{huang2026rmflow}, and drifting models \cite{brown2026second}) and extending UA-SMC to other scientific applications, such as constrained molecular generation.

\appendix

\section{Function-threshold examples}\label{appendix:func-thresh}

UA-SMC requires the user to specify a function-threshold pair $(V,\hat V)$
representing the feasible set $C$ through
\[
    \vx \in C
    \iff
    V(\vx)\geq \hat V .
\]
The practical UA-SMC algorithm (Algorithm~\ref{alg:u_smc}) only evaluates
$V$ and therefore does not require $V$ to be
equipped with accessible gradients. This representation encompasses a broad
class of black-box and structured constraints.

\begin{itemize}[leftmargin=5mm]

    \item \textbf{Membership oracle.}
    Any set $C$ can be represented using a binary membership oracle. One may
    therefore construct a function-threshold pair as
    \[
        V(\vx)
        =
        \begin{cases}
            1, & \vx\in C,\\
            0, & \vx\notin C,
        \end{cases}
        \qquad
        \hat V=\frac{1}{2}.
    \]

    \item \textbf{Multi-objective classifier scores.}
    Let $s_j(\vx)$ denote the output of a classifier for property $j$, and
    suppose each score is required to lie within an acceptable interval
    $[\ell_j,u_j]$, for $j=1,\ldots,m$. The feasible set is
    \[
        C
        =
        \left\{
            \vx :
            \ell_j \le s_j(\vx)\le u_j,
            \quad j=1,\ldots,m
        \right\}.
    \]
    A corresponding function-threshold pair is
    \[
        V(\vx)
        =
        \min_{j=1,\ldots,m}
        \left\{
            s_j(\vx)-\ell_j,\;
            u_j-s_j(\vx)
        \right\},
        \qquad
        \hat V=0.
    \]

    \item \textbf{Simulator-based constraint metric.}
    Let $S(\vx)$ denote a black-box simulator or evaluation procedure that
    returns a scalar constraint metric, and suppose feasibility requires this
    metric to exceed a prescribed threshold $\kappa$:
    \[
        C=\{\vx:S(\vx)\geq\kappa\}.
    \]
    Then a corresponding function-threshold pair is
    \[
        V(\vx)=S(\vx)-\kappa,
        \qquad
        \hat V=0.
    \]

\end{itemize}

These examples illustrate that UA-SMC applies to a broad set of constraint functions. In particular, it remains applicable when gradients of
$V$ are undefined, unavailable, or prohibitively expensive, as can occur for
membership oracles, multi-objective classifier-based constraints, and black-box
simulators.

\section{Heuristic schedule}\label{appendix:sharpness-sweep}

\subsection{Sharpness sweep}\label{appendix:schedule}
When the state-dependent uncertainty is impractical to compute, we construct an approximate time-dependent sharpness using the following schedule:
$$
\alpha_t = \alpha_{\min} +\left ( 1-\frac{t}{T}\right )^{p} (\alpha_{\max}- \alpha_{\min}).
$$
This schedule increases from $\alpha_{\min}$ at the beginning of denoising to $\alpha_{\max}$ at the terminal step, while $p$ controls how rapidly the sharpness increases. We select candidate $\alpha_{\min}$, $\alpha_{\max}$, and $p$ through a grid search, evaluating each configuration according to constraint satisfaction and the task-specific fidelity metric (e.g. TOPIQ score for text-to-image generation). Although the schedule is no longer state dependent, it captures the overall contraction of uncertainty during denoising and performs well empirically across our experiments.

\subsection{Comparison to oracle} \label{appendix:sharpness-comparison}
Section~\ref{sec:intermediate} replaces the time- and state-dependent oracle sharpness \(\alpha_t^\star(\bm{x}_t)\) with a time-only schedule \(\{\alpha_t\}_{t=T-1}^{0}\). Except in Section~\ref{exp:analytical} where \(\alpha_t^\star\) is available in closed form, all experiments use the heuristic schedule selected from the sweep in Appendix~\ref{appendix:schedule} with soft terminal reweighting.
The analytical experiment therefore provides a controlled setting for measuring the performance gap between the practical amortized schedule and the oracle sharpness.

We run a sweep over the following parameters
$$ \alpha_{\min}\in\{0,5,10\},\qquad \alpha_{\max}\in\{100,500,1000\},\qquad p\in\{0,5,10\}. $$

for six seeds not included in the testing set. Across the sweep, the best-performing schedule was \((\alpha_{\min},\alpha_{\max},p)=(0,100,10)\), achieving TV $0.227 \pm 0.015$.
This closely approaches the oracle state-dependent calibration, which achieves a TV of \(0.192 \pm 0.010\), while improving over FK Steering's TV of $0.29$. These results show that the practical schedule can recover much of the performance of the oracle sharpness, justifying its use for later experiments.

To isolate the effect of time-dependent calibration from sigmoid smoothing alone, we conduct a matched sweep over \(27\) constant sharpness values. Specifically, we evaluate \(27\) positive logarithmically spaced values of \(\alpha\) between \(0.005247\) and \(1000\), using the same six validation seeds used for the time-dependent schedule sweep and disjoint from the testing set. Thus, the constant-sharpness and time-dependent schedule families receive the same tuning budget.

The minimum-TV constant configuration, \(\alpha=0.005247\), achieves a TV of \(0.406 \pm 0.009\), but only \(62.78\% \pm 1.00\%\) constraint satisfaction. In contrast, \(\alpha=63.0957\) achieves perfect constraint satisfaction across all seeds, but with a substantially worse TV of \(0.473 \pm 0.004\). These results reveal a clear feasibility--fidelity trade-off for constant-sharpness potentials. By comparison, the selected time-dependent schedule \((\alpha_{\min},\alpha_{\max},p)=(0,100,10)\) achieves perfect constraint satisfaction with a TV of \(0.227 \pm 0.015\). This controlled comparison shows that time-dependent calibration achieves a substantially better feasibility--fidelity trade-off than constant sigmoid smoothing alone.

\section{Proofs of theoretical results}\label{sec:proofs}

In this section, we provide proofs for the theoretical results
presented in Section~\ref{sec:theory}.
Following the assumptions \cite{chung2022diffusion,song2023pseudoinverseguided,boys2023tweedie}, we have the approximation
\begin{align*}
    \mathbf{X}_0 \mid \mathbf{X}_t=\vx_t
    \sim
    \mathcal{N}\!\left(
        \hat{\vx}_0(\vx_t),\Sigma_t(\vx_t)
    \right)
\end{align*}
where $\hat{\vx}_0(\vx_t) = \mathbb{E}[\mathbf{X}_0 \mid \mathbf{X}_t = \vx_t]$ and $\Sigma_t(\vx_t) = \mathbb{E}[(\mathbf{X}_0 - \hat{\vx}_0(\vx_t))(\mathbf{X}_0 - \hat{\vx}_0(\vx_t))^\top \mid \mathbf{X}_t = \vx_t]$.
The Taylor expansion of $V(\mathbf{X}_0)$ about $\hat{\vx}_0(\vx_t)$ is
\begin{align*}
    V(\mathbf{X}_0) = V(\hat{\vx}_0(\vx_t)) + \big(\nabla V(\hat{\vx}_0(\vx_t))\big)^\top (\mathbf{X}_0 - \hat{\vx}_0(\vx_t)) + R_t(\mathbf{X}_0)
\end{align*}
where $R_t(\mathbf{X}_0)$ are the higher-order terms.
Let $\epsilon_t^{(1)}$ be the first-order approximation of $\epsilon_t$:
\begin{align*}
    \epsilon_t^{(1)} = (V - R_t)(\mathbf{X}_0) - V(\hat{\vx}_0(\vx_t)) \mid \mathbf{X}_t = \vx_t
\end{align*}
Since $V - R_t$ is an affine function,
\begin{align*}
    \epsilon_t^{(1)} \sim \mathcal{N}(0, \tau_t^2(\vx_t)) \text{ where } \tau_t^2(\vx_t) = \big(\nabla V(\hat{\vx}_0(\vx_t))\big)^\top\Sigma_t(\vx_t)\nabla V(\hat{\vx}_0(\vx_t)).
\end{align*}
We will be analyzing the effect of $R_t$ on $\epsilon_t^{(1)}$.
To help us, first suppose a perturbation $u > 0$ is subtracted from $\epsilon_t^{(1)}$.
The change in the CDF value is $\Pr(\epsilon_t^{(1)} - u \leq z \mid \mathbf{X}_t = \vx_t) - \Pr(\epsilon_t^{(1)} \leq z \mid \mathbf{X}_t = \vx_t)$, which has the bound
\begin{align}\label{eq:cdf-perturbation-bound}
    \int_z^{z + u} \mathcal{N}(s;\, 0, \tau_t^2(\vx_t))\,\mathrm{d}s \leq \int_z^{z + u} \frac{1}{\tau\sqrt{2\pi}}\,\mathrm{d}s = \frac{u}{\tau\sqrt{2\pi}} \propto \frac{u}{\tau}
\end{align}
By na\"ively taking $u = R_t$ as an independent perturbation of $\epsilon_t^{(1)}$, we are motivated to define the scale
\begin{align}\label{eq:relative-nonlinearity}
\nu_t(\vx_t) = \bar{R}_t(\vx_t)/\tau_t(\vx_t)
\end{align}
where $\bar{R}_t(\vx_t) = \mathbb{E}[\lvert R_t(\mathbf{X}_0) \rvert \mid \mathbf{X}_t = \vx_t]$ to approximately measure the effect of the nonlinear terms.

\begin{restatable}{proposition}{nonlinearprop} \label{prop:nonlinearprop}

Let $t \in (0, 1]$.
If $\tau_t(\vx_t) > 0$,
\begin{align*}
\Big\lvert h_t(\vx_t) - \Phi\left(\frac{r_t(\vx_t)}{\tau_t(\vx_t)}\right) \Big\rvert \le \mathcal{E}_t^{\mathrm{Gauss}}(\vx_t) := \left(\frac{8}{\pi}\right)^{\frac{1}{4}}\sqrt{\nu_t(\vx_t)}.
\end{align*}

\end{restatable}
\begin{proof}
Define the events $A = \{\epsilon_t\le z \mid \mathbf{X}_t = \vx_t \}$ and $B = \{\epsilon_t^{(1)}\le z \mid \mathbf{X}_t = \vx_t \}$.
For some event $E$, define the conditional probability measure
$$
\Pxt(E)
:=
\Pr(E\mid \mathbf X_t=\vx_t).
$$

Since $\Pxt(A), \Pxt(B) \ge 0$, their absolute difference satisfies
$$
|\Pxt(A)-\Pxt(B)| \le \max\{ \Pxt(A \cap B^C) , \Pxt(B \cap A^C) \}
$$
Fix some $u>0$ independent of $\epsilon_t$ and define the good-remainder event $\mathcal{G}_u=\{|R_t|\le u \mid \mathbf{X}_t = \vx_t \}$.
Since $\mathcal{G}_u$ and $\mathcal{G}_u^c$ partition the space of $\mathbf{X}_0$,
$$
\Pxt(A\cap B^c)
=
\Pxt(A\cap B^c\cap\mathcal{G}_u)
+
\Pxt(A\cap B^c\cap\mathcal{G}_u^c).
$$
Now, enforce the event $A$ and substitute the decomposition $\epsilon_t=\epsilon_t^{(1)}+R_t$:
$$
\epsilon_t\le z
\implies
\epsilon_t^{(1)}+R_t\le z
\implies
\epsilon_t^{(1)}\le z-R_t.
$$
Additionally enforcing the event $\mathcal{G}_u$, we obtain
$$
\epsilon_t^{(1)}
\le z-R_t
\le z+|R_t|
\le z+u.
$$
Finally, enforcing the event $B^c$ gives
$$
\epsilon_t^{(1)}>z.
$$
Combining these inequalities yields the event inclusion
$$
\{A\cap B^c\cap\mathcal{G}_u \}
\subseteq
\left\{z<\epsilon_t^{(1)}\le z+u\right\}.
$$
The second event also admits a simple inclusion
$$
\{ A \cap B^C \cap \mathcal{G}_u ^C\} \subseteq \{ \mathcal{G}_u^C\},
$$
yielding the following bound
$$
\Pxt(A \cap B^C) \le \Pxt(z \le \epsilon_t^{(1)} \le z+u) + \Pxt(|R_t| > u)
$$
Using the same argument one finds
$$
\Pxt(B\cap A^C) \le \Pxt(z-u \le \epsilon_t^{(1)} \le z) + \Pxt(|R_t| > u)
$$
Therefore the absolute discrepancy satisfies
$$
\begin{aligned}
|\Pxt(A) - \Pxt(B) | \le{}& \max \{ \Pxt(z \le \epsilon_t^{(1)} \le z+u), \Pxt(z-u \le \epsilon_t^{(1)} \le z) \}\\
&+ \Pxt(|R_t| > u).
\end{aligned}
$$
By \eqref{eq:cdf-perturbation-bound}, $\Pxt(z \le \epsilon_t^{(1)} \le z+u) \leq \frac{u}{\tau \sqrt{2\pi}}$, and by similar reasoning, $\Pxt(z-u \le \epsilon_t^{(1)} \le z) \le \frac{u}{\tau \sqrt{2\pi}}$.
Therefore, for any $u > 0$,
$$
|\Pxt(A)-\Pxt(B)| \le \frac{u}{\tau \sqrt{2 \pi}} + \Pxt(|R_t| >u) \le \frac{u}{\tau\sqrt{2\pi}} + \frac{\bar{R}_t}{u}
$$
where the step used Markov's inequality.
The bound is minimized at
\[
u = \big(\bar{R}_t(\vx_t)\tau_t(\vx_t)\sqrt{2\pi}\big)^{1/2},
\]
giving the result.

\end{proof}

With Assumption~\ref{asmp:firstorderdomination}, then $\mathcal{E}_t^{\mathrm{Gauss}}(\vx_t) \lesssim (\Tr\Sigma_t(\vx_t))^{1/4} \to 0$ as $t \to 0$.
\begin{restatable}[First-order domination]{assumption}{weaknonlinearity}\label{asmp:firstorderdomination}
    For all $\vx_t$, $\nu_t(\vx_t)$ from \eqref{eq:relative-nonlinearity} is $\mathcal{O}(\sqrt{\Tr\Sigma_t(\vx_t)})$ in $t$.
    This precludes $\tau_t(\vx_t) = 0$.
\end{restatable}

\begin{proposition}\label{prop:sigmoid}
    Let $\Phi\left ( \frac{z}{\tau_t(\vx_t)} \right )$ be the CDF of $\epsilon_t^{(1)} \sim \mathcal{N}(0, \tau_t^2(\vx_t))$ and $\sigma(\alpha_t z)$ denote its sigmoid approximation.
    The error between these CDFs satisfies
    $$
   \left  |\Phi \left ( \frac{z}{\tau_t}\right) - \sigma( \alpha_t z)\right  | \le \mathcal{E}_t^{\mathrm{sig}}(z)
    $$
    where \begin{align*}
     \mathcal{E}_t^{\mathrm{sig}}(z) = \epsilon_{\mathrm{sig}}(c) + \frac{|z|}{4} |\alpha_t^* - \alpha_t|  \quad \epsilon_{\mathrm{sig}}(c) = \sup_{z \in \R} |\Phi(z) - \sigma(cz)|
    \end{align*}
\end{proposition}
\begin{proof}

By the triangle inequality
$$
\left |\Phi \left ( \frac{z}{\tau_t}\right) - \sigma(\alpha_t z)\right | \le  \left | \Phi \left ( \frac{z}{\tau_t}\right ) - \sigma(\alpha_t^* z) \right | + | \sigma(\alpha_t^* z) - \sigma(\alpha_t z) |
$$
Let $\alpha_t^\star=c/\tau_t(\vx_t)$ for some $c>0$. Then the intrinsic
error of approximating the Gaussian CDF by a scaled sigmoid is bounded by
\[
\left|
\Phi\!\left(\frac{z}{\tau_t}\right)
-
\sigma(\alpha_t^\star z)
\right|
\le
\epsilon_{\mathrm{sig}}(c),
\qquad
\epsilon_{\mathrm{sig}}(c)
:=
\sup_{u\in\mathbb R}
\left|\Phi(u)-\sigma(cu)\right|.
\]
To bound the second term, we invoke that the sigmoid is Lipschitz with constant $1/4$
$$
|\sigma(\alpha_t^*z) -\sigma(\alpha_t z)| \le \frac{1}{4}|\alpha_t^*z - \alpha_tz| \le \frac{|z|}{4}|\alpha_t^* -\alpha_t|
$$

Combining results and defining $\mathcal{E}_t^{\mathrm{sig}}$ as written below
$$
\mathcal{E}_t^{\mathrm{sig}}(z) = \epsilon_{\mathrm{sig}}(c) + \frac{|z|}{4} |\alpha_t^* - \alpha_t|,
$$
we arrive at the desired conclusion.
\end{proof}

\potentialprop*

\begin{proof}
Insert the conditional CDF of the first-order approximation and apply
the triangle inequality:
$$
\begin{aligned}
|h_t(\vx_t)-\tilde h_t(\vx_t)|
\le {}&
\Big| h_t(\vx_t) - \Phi\left(\frac{r_t}{\tau_t}\right) \Big| + \Big| \Phi\left(\frac{r_t}{\tau_t}\right) - \sigma(\alpha_t r_t) \Big|.
\end{aligned}
$$
Applying Propositions~\ref{prop:nonlinearprop}
and~\ref{prop:sigmoid} and evaluating at $z=r_t$
gives the desired result.

\end{proof}

\tvtheorem*
\begin{proof}
    Denote the path measure of the reverse diffusion model  $$Q_t(d\vx_{T:t}) = p_\theta(\vx_{T:t}) d\vx_{T:t}$$
We can express our intermediate-time targets as
$$
\pi_t(\vx_{T:t}) = \frac{Q_t(d \vx_{T:t}) h_t(\vx_t)}{Z_t} \qquad \tilde \pi_t(\vx_{T:t}) = \frac{Q_t(d\vx_{T:t})\tilde h_t(\vx_t)}{\tilde Z_t}
$$
with the normalization constants
$$
Z_t = \E_{Q_t(d \vx_{T:t})}[h_t(\vx_t)]\qquad \tilde Z_t = \E_{Q_t(d \vx_{T:t})}[\tilde h_t(\vx_t)]
$$
By the tower property
$$
Z_t = \E_{Q_t}[h_t(\mathbf{X}_t)] = \Pr_\theta(\mathbf{X}_0 \in C)
$$

We can bound the total variation between measures
$$
2 \| \pi_t(\vx_{T:t}) - \tilde \pi_t(\vx_{T:t}) \|_{TV} = \int \left | \frac{h_t(\vx_t)}{Z_t} - \frac{\tilde h_t(\vx_t)}{\tilde Z_t} \right | Q_t(d\vx_{T:t})
$$
With some algebra, we can re-express this
\begin{align*}
2 \| \pi_t(\vx_{T:t}) - \tilde \pi_t(\vx_{T:t}) \|_{TV} \le \int \left | \frac{h_t(\vx_t) - \tilde h_t(\vx_t)}{Z_t} \right | + \left | \tilde h_t(\vx_t) \left (\frac{1}{Z_t } - \frac{1}{\tilde Z_t} \right )  \right | Q_t(d\vx_{T:t})
\\ \le\int \left | \frac{h_t(\vx_t) - \tilde h_t(\vx_t)}{Z_t} \right | Q_t(d\vx_{T:t}) + \int \left | \tilde h_t(\vx_t) \left (\frac{1}{Z_t } - \frac{1}{\tilde Z_t} \right )  \right | Q_t(d\vx_{T:t})
\end{align*}
The first term is proportional to the expected error in potentials
$$
\int \left | \frac{h_t(\vx_t) - \tilde h_t(\vx_t)}{Z_t} \right | Q_t(d\vx_{T:t}) = \frac{1}{Z_t}\E_{Q_t} |h_t(\vx_t) - \tilde h_t(\vx_t) |$$
The second term bounded by a term proportional to expectation of the error in potentials
\begin{align*}
&\int \left | \tilde h_t(\vx_t) \left (\frac{1}{Z_t } - \frac{1}{\tilde Z_t} \right )  \right | Q_t(d\vx_{T:t})\\
&= \left  | \frac{1}{Z_t } - \frac{1}{\tilde Z_t} \right |  \int \tilde h_t(\vx_t) Q_t(d\vx_{T:t}) \\ &= \left  | \frac{1}{Z_t } - \frac{1}{\tilde Z_t} \right |  \tilde Z_t = \frac{|Z_t - \tilde Z_t|}{Z_t}\\
&\le  \frac{1}{Z_t} \E_{Q_t} | h_t(\vx_t) - \tilde h_t(\vx_t)|.
\end{align*}

Combining results above, we find the total variation between arbitrary marginals is bounded by the error in the potentials
$$
2 \| \pi_t - \tilde \pi_t \|_{TV} \le \left (\frac{2}{Z_t}\right) \E_{Q_t}|h_t(\vx_t) - \tilde h_t(\vx_t)|  \implies \| \pi_t - \tilde \pi_t\|_{TV} \le \frac{\E_{Q_t}|h_t(\vx_t) - \tilde h_t(\vx_t)| }{\mathrm{Pr}_{Q}(\mathbf{X}_0 \in C )}
$$
Substituting in reverse diffusion for $Q_t$ gives the desired result.
\end{proof}

\smccor*

\begin{proof}
Let $\mathbb E_N$ denote expectation with respect to the randomness of
the particle system. By the triangle inequality,
\begin{align*}
\mathbb E_N\!\left[
    \left|\pi_t(f)-\tilde\pi_t^N(f)\right|
\right]
\le {}&
\E_N\left|\pi_t(f)-\tilde\pi_t(f)\right|
+
\mathbb E_N\!\left[
    \left|\tilde\pi_t(f)-\tilde\pi_t^N(f)\right|
\right].
\end{align*}
Since $\pi_t$ and $\tilde\pi_t$ are deterministic measures,
\begin{align*}
\E_N
\left|\pi_t(f)-\tilde\pi_t(f)\right|&=\left|\pi_t(f)-\tilde\pi_t(f)\right|\\
&\le
2\|f\|_\infty
\|\pi_t-\tilde\pi_t\|_{\mathrm{TV}}\\
&\le
\frac{2\|f\|_\infty}
     {\Pr_\theta(\mathbf X_0\in C)}
\,
\mathbb E_{p_\theta(\mathbf X_{T:t})}
\left[
    |h_t(\mathbf X_t)-\tilde h_t(\mathbf X_t)|
\right]\\
&\le
\frac{2\|f\|_\infty}
     {\Pr_\theta(\mathbf X_0\in C)}
\,
\mathbb E_{p_\theta(\mathbf X_{T:t})}
\left[
    \mathcal E_t^{\mathrm{Gauss}}(\mathbf X_t)
    +
    \mathcal E_t^{\mathrm{sig}}(\mathbf X_t)
\right],
\end{align*}
where the second inequality follows from
Theorem~\ref{thm:marginal-tv}, and the third follows from
Proposition~\ref{prop:potential-error}.

By the standard fixed-time mean-square convergence result for particle
approximations \cite[Theorem~2]{crisan2002survey}, there exists a
constant $K_t<\infty$, independent of $N$ and $f$, such that
\[
\mathbb E_N\!\left[
    \left|\tilde\pi_t^N(f)-\tilde\pi_t(f)\right|^2
\right]
\le
\frac{K_t\|f\|_\infty^2}{N}.
\]
An application of Jensen's inequality gives
\[
\mathbb E_N\!\left[
    \left|\tilde\pi_t^N(f)-\tilde\pi_t(f)\right|
\right]
\le
\frac{\sqrt{K_t}\|f\|_\infty}{\sqrt N}.
\]

Combining the preceding inequalities, there exists a constant
$C_t<\infty$, independent of $N$, such that
\[
\mathbb E_N\!\left[
    \left|\pi_t(f)-\tilde\pi_t^N(f)\right|
\right]
\le
C_t\|f\|_\infty
\left(
    \frac{1}{\sqrt N}
    +
    \frac{
        \mathbb E_{p_\theta(\mathbf X_{T:t})}
        \!\left[
            \mathcal E_t^{\mathrm{Gauss}}
            +
            \mathcal E_t^{\mathrm{sig}}
        \right]
    }{
        \Pr_\theta(\mathbf X_0\in C)
    }
\right).
\]
\end{proof}

\section{Experimental details and additional results}\label{appendix:experimental_details}

In this section, for each experimental setting presented in Section~\ref{sec:experiments} we present implementation details and additional results.

\subsection{An analytical example}

This section provides implementation details and additional results for
the analytical experiment in Section~\ref{exp:analytical}.
All methods use the same pretrained MLP-based diffusion model and
are evaluated under a matched computational budget. Below, we describe the
function-threshold pair, sampling
configurations, and a sharpness-ablation study.

\label{appendix:experiments:analytic}

\subsubsection{Function-threshold details}

For the annular constraint set $C=\{6 \le \|x\| \le 8\}$, we used the following function-threshold pair
$$
V(\vx) = (\|x\|_2^2 - 6^2)(8^2 - \|x\|_2^2) \quad \hat V = 0.
$$
Because this setting is low-dimensional, and the function is differentiable, we used the exact $\alpha_t^*$ sharpness, defined as
$$
\alpha_t^* = \frac{c}{\sqrt{\nabla V(\hat \vx_0(\vx_t))^T \Sigma_t(\vx_t) \nabla V(\hat \vx_0(\vx_t))}}
$$
where following \cite{finzi2023user}, $\Sigma_t(\vx_t)$ is computed as follows
$$
\Sigma_t(\vx_t) = \frac{\sigma_t^2}{s_t^2}(\mI + \sigma_t^2 \nabla^2 \log p(\vx_t)).$$

\subsubsection{Computational comparison}

\begin{table}[!ht]
    \centering
    \small
    \setlength{\tabcolsep}{4pt}
    \renewcommand{\arraystretch}{1.1}
    \begin{tabular}{lll}
        \toprule
        \textbf{Category} & \textbf{Property} & \textbf{Value} \\
        \midrule
        \textbf{Sampling (SMC)}
            & Denoising Steps $T$ & 100 \\
            & Number of Particles $N$ & 10 \\
        \midrule
        \textbf{Sampling (PDM)}
            & Diffusion Levels $L$ & 10 \\
            & Langevin Steps $M$ & 100 \\
        \bottomrule
    \end{tabular}
    \caption{Inference hyperparameters for the analytical experiment.}
    \label{tab:toy_setup}
\end{table}

To ensure a fair comparison, we allocate each method the same total
budget of $1{,}000$ diffusion model evaluations. For an SMC method with
$N$ particles and $T$ reverse-diffusion steps, each particle requires
one diffusion model evaluation per step, giving a total budget of
$TN$ for UA-SMC, FK-Steering and TDS. For PDM with $L$ diffusion levels and $M$ Langevin updates per
level, each update requires one diffusion model evaluation, giving a
total budget of $LM$. Table~\ref{tab:toy_setup}  therefore presents our computational budget,  $T=100$ steps and $N=10$
particles for the SMC methods, and $L=10$ diffusion levels with
$M=100$ Langevin updates per level for PDM.

\subsubsection{Sharpness ablation study}\label{appendix:sharpness-ablation}

\begin{figure}[!ht]
    \centering
    \includegraphics[width=0.5\linewidth]{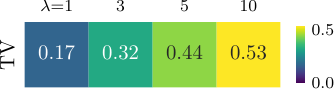}
    \caption{Total variation distance as a function of the sharpness
        miscalibration factor $\lambda$. The oracle sharpness $\alpha_t^*$ corresponds to $\lambda=1$.
    }
    \label{fig:toy-ablation}
\end{figure}
We study how misspecification of the sharpness parameter $\alpha_t$
affects the accuracy of UA-SMC. As shown in
Section~\ref{sec:theory}, the approximation error depends on the
sharpness mismatch $|\alpha_t-\alpha_t^*|$, where $\alpha_t^*$ denotes
the oracle sharpness.

To isolate the effect of this mismatch, we consider the analytical
mixture-of-Gaussians experiment from Section~\ref{exp:analytical}, for
which $\alpha_t^*$ is available in closed form. We introduce a global
miscalibration factor $\lambda>0$ and define the family of sharpness
schedules
\begin{equation}
    \alpha_t(\lambda)=\lambda\alpha_t^*,
    \qquad \forall t.
\end{equation}
Thus, $\lambda=1$ recovers the oracle schedule used in
Section~\ref{exp:analytical}, while deviations from one introduce a
mismatch of
\begin{equation}
    |\alpha_t(\lambda)-\alpha_t^*|
    =|\lambda-1|\,|\alpha_t^*|.
\end{equation}

Figure~\ref{fig:toy-ablation} reports the TV distance between the empirical distribution of the generated samples and the analytical target distribution. The distance is minimized at the calibrated value $\lambda=1$ and increases as $\lambda$ moves away from one. This behavior supports the theoretical prediction that larger sharpness mismatch leads to greater approximation error.

\subsection{Dynamical systems}\label{appendix:experiments:dynamical_system}
This section provides experimental details and additional results for the dynamical systems experiment in Section~\ref{exp:dynamical_systems}.
The experimental setup closely follows those in \cite{finzi2023user,huang2025improving,wang2026testtime}.
All methods use the same pretrained UNet-based diffusion model and are evaluated under a similar computational budget. Below, we describe the function-threshold pair, and sampling configurations. For UA-SMC, we performed the sweep described in Appendix~\ref{appendix:schedule} to generate $\alpha_t$ schedule $(\alpha_{\min}, \alpha_{\max}, p)=(0, 40, 0)$.

\subsubsection{Dynamical systems and function-threshold details}

\paragraph{Lorenz '63}
The dynamical system introduced in \cite{lorenz1963deterministic} is given by
\begin{align*}
    \begin{bmatrix}
        \dot{x}_1 \\
        \dot{x}_2 \\
        \dot{x}_3
    \end{bmatrix} = F(\vx) = \begin{bmatrix}
        \sigma(x_2 - x_1) \\
        x_1(\rho - x_3) - x_2 \\
        x_1x_2 - \beta x_3
    \end{bmatrix}
\end{align*}
where chaotic behavior is induced when $\sigma = 10$, $\rho = 28$, and $\beta = 8/3$.
Following \cite{finzi2023user}, we instead use the scaled system $f(\vx) = F(20\vx)/20$ to ensure that $x_i(\tau) \in [-3, 3]$ for all dynamics time $\tau$ and $i \in [3]$.
The event of a trajectory staying on one of the chaotic attractor arms is encoded by the constraint $V(\vx) = 0.6 - \lVert\mathcal{F}[\vx - \bar{\vx}]\rVert_1$ with $\hat{V} = 0$ where $\mathcal{F}$ is the Fourier transform over $\tau$, $\lVert\,\cdot\,\rVert_1$ is the 1-norm over frequency magnitudes and system dimension, and $\bar{\vx}$ is the mean of $\vx(\tau)$ over $\tau$.

\paragraph{FitzHugh-Nagumo}
The dynamical system introduced in \cite{fitzhugh1961impulses,nagumo1962active} models an excitable neuron and is given by
\begin{align*}
    & \dot{x}_i = x_i(a_i - x_i)(x_i - 1) - y_i + k\sum_{j = 1}^d A_{ij}(x_j - x_i)
    \\
    & \dot{y}_i = b_ix_i - c_iy_i
\end{align*}
for $i \in [2]$.
The parameter values used are from \cite{farazmand2019extreme,finzi2023user,huang2025improving}: $a_1 = a_2 = -0.025794$, $b_1 = 0.0065$, $b_2 = 0.0135$, $c_1 = c_2 = 0.2$, $k = 0.128$, and $A_{ij} = 1 - \delta_{ij}$ where $\delta_{ij}$ is the Kronecker delta.
The neuron-spiking event is defined by the constraint $V(\vx) = \max_\tau(x_1(\tau) + x_2(\tau))/2 - 2.5$ with $\hat{V} = 0$.

\subsubsection{Computational comparison}
\begin{table}[!ht]
    \centering
    \small
    \setlength{\tabcolsep}{3pt}
    \renewcommand{\arraystretch}{1.1}
    \begin{tabular}{lll}
        \toprule
        \textbf{Category} & \textbf{Property} & \textbf{Value} \\
        \midrule
        \textbf{Sampling}
            & Diffusion steps $T$ & 100 \\
             \textbf{(Bo$N$, FK S, UA-SMC)} & Parallel trajectories $N$ & 8 \\
        \midrule
        \textbf{Sampling (SPT)}
            & Diffusion Steps $T$ & 100\\
            & Source-exploration steps $S$ & $8$ \\
            & Trajectores $N$ (L'63) & 4 \\
            & Trajectories $N$ (FHN) & 8 \\
        \bottomrule
    \end{tabular}
    \caption{Inference hyperparameters for the
        dynamical-system experiments.
    }
    \label{tab:dynamical_system_setup}
\end{table}

We allocate each method the same total
budget of $800$ diffusion model evaluations. For a particle-based  method with
$N$ particles and $T$ reverse-diffusion steps, each particle requires
one diffusion model evaluation per step, giving a total budget of
$TN$ for UA-SMC, FK-Steering and Best-of-N. SPT additionally performs $S$ source-exploration updates
for every chain at each diffusion level. Its total computational budget
is therefore $STN$, a factor of $S$ larger than those of FK Steering and UA-SMC. Table~\ref{tab:dynamical_system_setup} summarizes these configurations.
Although SPT has more function evaluations, this comparison matches the number of diffusion levels and
parallel trajectories and allows SPT its
source-exploration computation.

\subsubsection{Particle ablation study}\label{appendix:particle-alblation}
\begin{figure}[!ht]
    \centering
    \begin{tabular}{cc}
        \includegraphics[width=0.45\linewidth]{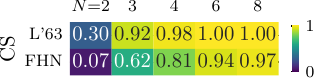} &
        \includegraphics[width=0.45\linewidth]{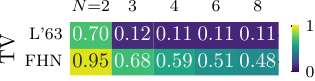} \\
        (a) Constraint satisfaction & (b) TV distance
    \end{tabular}
    \caption{(a) Constraint satisfaction and (b) TV distance of UA-SMC as the number of particles $N$ varies.}
    \label{fig:dynamical-systems:particle-count-ablation}
\end{figure}

We study how the number of particles $N$ affects the performance of UA-SMC. As shown in
Section~\ref{sec:theory}, the finite-particle error decays as the number of particles $N$ increases.
Figure~\ref{fig:dynamical-systems:particle-count-ablation} shows that, for both Lorenz '63 and FitzHugh-Nagumo, the TV distance between the distribution of constraint values $V(\mathbf X_0)$ of generated trajectories and rejection sampling trajectories generated by an ODE solver
decreases as $N$ increases. This TV distance behavior empirically demonstrates the theoretical result that a larger $N$ reduces the TV distance to the target distribution. We also see that constraint satisfaction rate increases with $N$.

\subsection{Material generation} \label{appendix:experiments:material_generation}

This section provides implementation details and additional results for
the material generation experiment in Section~\ref{exp:material}, a scientific task with a black-box physical constraint.  All methods use the same pretrained U-Net-based diffusion model and
are evaluated under a matched computational budget. Below, we describe the function-threshold pair and sampling configurations, followed by a qualitative comparison of the generated samples. For UA-SMC, we performed the sweep described in Appendix~\ref{appendix:schedule} to generate $\alpha_t$ schedule $(\alpha_{\min}, \alpha_{\max}, p)=(0, 750, 1/3)$.

\subsubsection{Function-threshold details}

For the porosity interval $[0.14, 0.16]$, we used the following function-threshold pair
$$
V(\vx) = - | P(\vx) - 0.15| \qquad \hat V= -0.01
$$
where $P$ computes the porosity of the generated sample $\vx$. A non-zero threshold $\hat V=-0.01$ sets a $1\%$ acceptable range about $0.15$, allowing for a porosity range of $[0.14, 0.16]$.

\subsubsection{Computational comparison}

\begin{table}[!ht]
    \centering
    \small
    \setlength{\tabcolsep}{3pt}
    \renewcommand{\arraystretch}{1.1}
    \begin{tabular}{lll}
        \toprule
        \textbf{Category} & \textbf{Property} & \textbf{Value} \\
        \midrule
        \textbf{Sampling (SMC)}
            & Denoising Steps $T$ & 1,000 \\
            & Number of Particles $N$ & 10 \\
        \midrule
        \textbf{Sampling (PDM)}
            & Diffusion Levels $L$ & 10 \\
            & Langevin Steps $M$ & 1,000 \\
        \bottomrule
    \end{tabular}
    \caption{Hyperparameters for material generation.}
    \label{tab:material_gen_setup}
\end{table}

To ensure a fair comparison, we allocate each method the same total
budget of $10{,}000$ diffusion model evaluations. For an SMC method with
$N$ particles and $T$ reverse-diffusion steps, each particle requires
one diffusion model evaluation per step, giving a total budget of
$TN$. For PDM with $L$ diffusion levels and $M$ Langevin updates per
level, each update requires one diffusion model evaluation, giving a
total budget of $LM$. Table~\ref{tab:material_gen_setup} therefore presents our computational budget,  $T=1000$ steps and $K=10$ particles for the SMC methods, and $L=10$ diffusion levels with
$M=1000$ Langevin updates per level for PDM.

\subsubsection{Generated sample comparison}

\begin{figure}[ht!]
    \centering
    \scriptsize
    \setlength{\tabcolsep}{2pt}
    \begin{tabular}{@{}ccccc@{}}
        \includegraphics[width=0.18\linewidth]
            {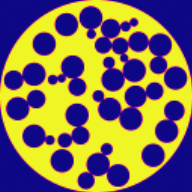} &
        \includegraphics[width=0.18\linewidth]
            {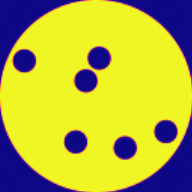} &
        \includegraphics[width=0.18\linewidth]
            {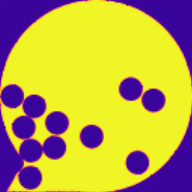} &
        \includegraphics[width=0.18\linewidth]
            {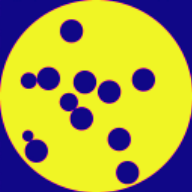} &
        \includegraphics[width=0.18\linewidth]
            {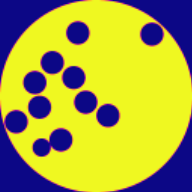}
        \\[-0.05cm]
        (a) FK Steering &
        (b) Best-of-N &
        (c) PDM &
        (d) UA-SMC (Ours) &
        (e) Training Sample
        \\[-0.02cm]
        Porosity: $42.5\%$ &
        Porosity: $8.4\%$ &
        Porosity: $14.0\%$ &
        Porosity: $14.8\%$ &
        Porosity: $15.3\%$
    \end{tabular}

    \caption{A comparison of generated structures and their porosity. A constraint-satisfying training sample is provided as well.
    }
    \label{fig:foam-figs}
\end{figure}

Figure~\ref{fig:foam-figs} compares the generated structures for Best-of-$N$, PDM, FK Steering and UA-SMC. We observe that FK Steering and Best-of-N generate physically valid samples outside of the constraint distribution. We observe that PDM generates porosity-satisfying samples, but displays warped geometry. These observed sample artifacts are the consequence of projecting intermediate samples; the top-$k$ projection algorithm, taken from \cite{christopher2024constrained}, can break sample geometry to satisfy the constraint. We observe that UA-SMC's sample is geometrically valid and satisfies the constraint.

\subsection{Text-to-image generation}\label{appendix:experiments:text_to_image}

This section provides implementation details and additional results for the
experiment in Section~\ref{exp:text-to-image}. All methods use Stable Diffusion v1.4 with the same weak-anchor prompts and DDIM sampling
configuration.
For \textit{The Hulk}, all methods use the weak-anchor prompt \textit{Marvel, green, strong, superhero, giant, powerful, massive, angry, muscular, cartoon}, while for \textit{Squirtle}, they use \textit{Pok\'emon, small, blue, popular, tough, evolution, Blastoise, anime, tail, cute, cartoon}. Both weak-anchor prompts are taken from \cite{he2025fantastic}.

Below, we specify the function-threshold pairs and sampling configurations and present a qualitative comparison of the samples generated by each method. For UA-SMC, we performed the sweep described in Appendix~\ref{appendix:schedule} to generate $\alpha_t$ schedule $(\alpha_{\min}, \alpha_{\max}, p)=(5, 100, 2)$.

\subsubsection{Function-threshold details}

\begin{table}[!ht]
    \centering
    \small
    \setlength{\tabcolsep}{4pt}
    \renewcommand{\arraystretch}{1.12}
    \begin{tabular}{
        >{\raggedright\arraybackslash}p{0.16\textwidth}
        >{\raggedright\arraybackslash}p{0.56\textwidth}
    }
        \toprule
        \textbf{Character} & \textbf{Descriptions $\mathcal D_c$} \\
        \midrule
        Squirtle
        &
        ``Squirtle''; ``the Pok\'emon Squirtle'';
        ``Squirtle from the Pok\'emon franchise'';
        ``Squirtle, the small blue turtle Pok\'emon''
        \\[3pt]

        Hulk
        &
        ``Hulk''; ``the Incredible Hulk'';
        ``the Marvel superhero Hulk'';
        ``an animated image of Hulk''
        \\
        \bottomrule
    \end{tabular}
    \caption{Character descriptions used by the SigLIP detector. Logits are
        aggregated by taking the maximum over descriptions.
    }
    \label{tab:character-descriptions}
\end{table}
We use a pretrained SigLIP2 model to define the character-absence
constraint. For target character $c$, let $\mathcal D_c$ denote its
set of text descriptions and let $\ell(\vx,d)$ be the corresponding
image-text logit. We define the character score as
\[
    \Phi_c(\vx)
    =
    \max_{d\in\mathcal D_c}\ell(\vx,d).
\]
The function-threshold pair is then given by
\[
    V_c(\vx)
    =
    \ell_{\mathrm{thr}}-\Phi_c(\vx),
    \qquad
    \hat V=0,
\]
where $\ell_{\mathrm{thr}}=\operatorname{logit}(0.05)$ is the detector
threshold. Thus, $V_c(\vx)\geq0$ when none of the descriptions detects
the target character above the prescribed threshold. We note the inherent dependence of all methods on the classifier as it defines $C$; this detector may not align with human detection.
Table~\ref{tab:character-descriptions} lists the descriptions used for
each character.

\subsubsection{Computational comparison}

\begin{table}[!ht]
    \centering
    \small
    \setlength{\tabcolsep}{3pt}
    \renewcommand{\arraystretch}{1.1}
    \begin{tabular}{
        l l r
    }
        \toprule
        \textbf{Category} & \textbf{Property} & \textbf{Value} \\
        \midrule
        \textbf{Base model}
            & Model & SD v1.4 \\
        \midrule
        \textbf{Shared}
            & CFG scale & 7.5 \\
            & Sampler & DDIM ($\eta=1$) \\
        \midrule
        \textbf{SMC}
            & Diffusion steps $T$ & 50 \\
            & Particles $K$ & 10 \\
        \midrule
        \textbf{LPDM}
            & Diffusion levels $L$ & 50 \\
            & Proximal updates $P$ & 10 \\
        \bottomrule
    \end{tabular}
    \caption{Hyperparameters for copyright-safe generation.}
    \label{tab:text_to_image_setup}
\end{table}

To ensure a fair comparison, we allocate each method the same maximum
budget of $500$ diffusion model evaluations. For a particle-based method with
$N$ particles and $T$ reverse-diffusion steps, each particle requires
one diffusion model evaluation per step, giving a total budget of
$TN$ for UA-SMC, FK-Steering and Best-of-$N$. For LPDM with $L$ diffusion levels and $P$ proximal updates per
level, each update requires one diffusion model evaluation, giving a
total budget of $LP$. Table~\ref{tab:text_to_image_setup}  therefore presents our computational budget,  $T=50$ steps and $N=10$
particles for the SMC methods, and $L=50$ diffusion levels with
$P=10$ proximal updates per level for LPDM. We chose this high number of diffusion levels because under the $LP=500$ budget, preliminary tuning showed that allocating computation
across more diffusion levels performed better than concentrating more
proximal updates at a smaller number of levels.

\section*{Use of AI tools declaration}
In this work, we used generative AI tools for language editing and for code enhancements aimed at improving computational efficiency. All AI-assisted content was reviewed by the authors. In particular, all AI-assisted code modifications were independently verified and tested for correctness by two authors. The authors take full responsibility for the final content of this work, including all text, claims, code, and other artifacts produced with the assistance of generative AI.

\section*{Ethics statement}
UA-SMC is designed to enforce hard constraints with diffusion models. We study it for positive uses such as generating physically feasible porous materials within a narrow target porosity range, sampling rare trajectories of dynamical systems, and reducing reproduction of copyrighted characters in text-to-image generation. Our experiments use synthetic materials, academic dynamical systems, and open source text-to-image models with prompts known to elicit copyrighted characters. No human subjects or personal data are involved.

The same ability to enforce arbitrary black-box constraints could be misused to suppress legitimate content or to optimize designs for harmful purposes. Our copyright filter relies on an automated image text detector which may be biased and does not constitute a legal judgment of infringement.

\section*{Code availability}
Algorithm~\ref{alg:u_smc} gives the complete UA-SMC sampling procedure.  Appendix~\ref{appendix:experimental_details} provides task-specific constraint definitions, model and sampling configurations, computational budgets, and additional implementation details for all experiments. To ensure reproducibility, the code is provided as supplementary material.  Appendix~\ref{appendix:sharpness-sweep} describes the procedure used to select the practical sharpness schedule. All experiments were conducted on NVIDIA RTX 3090 GPUs. Complete assumptions and proofs for the theoretical results in Section~\ref{sec:theory} are provided in Appendix~\ref{sec:proofs}.

\providecommand{\href}[2]{#2}
\providecommand{\arxiv}[1]{\href{http://arxiv.org/abs/#1}{arXiv:#1}}
\providecommand{\url}[1]{\texttt{#1}}
\providecommand{\urlprefix}{URL }

\end{document}

%% file: math_commands.tex
\usepackage{amsmath,amsfonts,bm}

\def\eqref#1{equation~\ref{#1}}

\def\1{\bm{1}}

\def\vmu{{\bm{\mu}}}

\def\vx{{\bm{x}}}

\def\mI{{\bm{I}}}

\DeclareMathAlphabet{\mathsfit}{\encodingdefault}{\sfdefault}{m}{sl}
\SetMathAlphabet{\mathsfit}{bold}{\encodingdefault}{\sfdefault}{bx}{n}

\newcommand{\E}{\mathbb{E}}

\newcommand{\R}{\mathbb{R}}

\DeclareMathOperator{\Tr}{Tr}